\documentclass[11pt]{amsart}
\usepackage[margin=1in]{geometry}
\usepackage{amsmath,amssymb,mathtools,booktabs,array}
\usepackage{microtype}
\usepackage{tikz-cd}
\usepackage[colorlinks=true,linkcolor=blue,citecolor=blue,urlcolor=blue]{hyperref}
\hypersetup{pdftitle={Rank-excess decomposition and Second Main Theorems for hyperplanes and hypersurfaces}}
\newtheorem{theorem}{Theorem}[section]
\newtheorem{proposition}[theorem]{Proposition}
\newtheorem{lemma}[theorem]{Lemma}
\newtheorem{corollary}[theorem]{Corollary}
\theoremstyle{definition}\newtheorem{definition}[theorem]{Definition}
\theoremstyle{remark}
\numberwithin{equation}{section}
\newcommand{\PP}{\mathbb P}\newcommand{\CC}{\mathbb C}
\newcommand{\OO}{\mathcal O}\newcommand{\Nev}{\operatorname{Nev}_{\mathrm{bir}}}
\newcommand{\supp}{\operatorname{Supp}}\newcommand{\codim}{\operatorname{codim}}
\newcommand{\Div}{\operatorname{div}}\newcommand{\vol}{\operatorname{vol}}
\newcommand{\exc}{\leq_{\mathrm{exc}}}
\renewcommand{\aa}{\mathfrak a}\newcommand{\ff}{\mathfrak f}
\title[A birational approach to the Second Main Theorem]{A birational approach to the Second Main Theorem}
\author{Min Ru}
\address{
 Department  of Mathematics\newline
\indent University of Houston\newline
\indent Houston,  TX 77204, U.S.A.} 
\email{mru2@central.uh.edu}
\author{Zhe Wang}
\address{
 Department  of Mathematics\newline
\indent University of Houston\newline
\indent Houston,  TX 77204, U.S.A.} 
\email{zwang224@cougarnet.uh.edu}
\thanks{2020\ {\it Mathematics Subject Classification}: Primary 32H30; Secondary 32Q45, 30D35,  14G40}
\thanks{The research of Min Ru is supported in part by Simons Foundations grant award \#531604 and \#521604}
\thanks{ORCID number for Min Ru:  0000-0002-3938-5919}
\thanks{ORCID number for Zhe Wang: 0009-0007-8197-0947}

\date{}
\begin{document}
\begin{abstract}
This paper develops a systematic rank–excess approach to the Second Main Theorem for hypersurfaces in subgeneral position, building on the birational Nevanlinna theory of Ru and Vojta \cite{RuVojta}. The approach decomposes the sum of the hypersurface divisors into rank and excess Cartier b-divisors. The rank part is controlled by Ru’s method \cite{Ru2004}, while critical partial flags provide an exact description of the excess. For hyperplanes, this framework yields a new and simpler proof of Nochka’s theorem without using Nochka weights. With a suitable modification, the method also establishes a Second Main Theorem for hypersurfaces with the bound   $\frac32(2N-n+1)-\frac12-\frac{4(N-n)}{n+2}$ when $n$ is even and 
 $\frac32(2N-n+1)-1-\frac{2(N-n)}{n+1}$ when $n$ is  odd, which  improves
the Heier–Levin bound $\frac32(2N-n+1)$. Going further, we develop a more refined approach that combines carefully constructed filtration-adapted bases with codimension-two Samuel intersection theory. This yields the sharp bound $(2N-n+1)$  in dimensions at most four, together with an explicit bound in higher dimensions.
 \end{abstract}
 \maketitle
\section{Introduction and main results}
The Second Main Theorem is a fundamental result in Nevanlinna theory, describing the extent to which a holomorphic curve can approach a collection of divisors. For hypersurfaces in general position in $\mathbb P^n$, the first named author's Second Main Theorem gives the bound $(n+1)$ for algebraically nondegenerate holomorphic curves; see \cite{Ru2004,Ru2009}.
 For hyperplanes in $N$-subgeneral position, the Cartan–Nochka theorem gives the sharp bound $(2N-n+1)$, together with counting functions truncated at level $n$.  Extending this bound to hypersurfaces in subgeneral position is substantially more difficult, owing to the more complicated scheme-theoretic structure of their intersections.
 
The purpose of this paper is to develop a unified birational approach to these problems, based on a decomposition of the target divisor into its rank and excess components. Our method builds on the birational Nevanlinna theory of Ru and Vojta \cite{RuVojta} and provides a geometric alternative to the classical use of Nochka weights.

Let $D_1,\ldots,D_q$ be hypersurfaces in
$\PP^n(\CC)$. Let $N\ge n$. The family is in \emph{$N$-subgeneral position} if
\begin{equation}\label{subgeneral}
 \bigcap_{i\in I}\supp D_i=\varnothing\qquad\text{whenever }|I|=N+1.
\end{equation}
Different indices may correspond to hypersurfaces with the same support.  We use the standard (see \cite{RuBook})  proximity, counting, and characteristic
functions, denoted by $m_f(r,D)$, $N_f(r,D)$, and $T_f(r)$, respectively.
Counting truncated at $n$ is denoted by $N_f^{[n]}(r, D)$. 

After equalizing degrees, write $L=\OO_{\PP^n}(d)$ and $D=\sum_iD_i$ where $\deg D_i=d$, for $i=1,2,\dots,q$.
 For a divisorial valuation $v$, define the active set $A_t(v)=\{i:v(D_i)\ge t\}$, $ t>0.$
For an index set $S\subset \{1, 2, \dots, q\}$  with nonempty common intersection, define
$
r(S)=\operatorname{codim}
\bigcap_{i\in S}\operatorname{Supp}D_i,$ and $\operatorname{null}(S)=|S|-r(S).$
The rank–excess decomposition $
D=R+E$ 
is characterized by
$
v(R)=\int_0^\infty r(A_t(v))dt,$ and $v(E)=\int_0^\infty\operatorname{null}(A_t(v))dt.$
Both $R$  and $E$ are effective Cartier b-divisors in the sense of Ru-Vojta \cite{RuVojta}. This decomposition separates the contribution of independent intersection conditions from the excess arising from their geometric dependence.
The rank component is controlled by Ru's method \cite{Ru2004}, which gives 
$m_f(r,R)\le_{\mathrm{exc}}
(n+1+\epsilon)T_{f,L}(r).$
The excess component admits an exact description as a finite join of b-divisors associated with critical partial flags. The estimation of $m_f(r, E)$  is the central problem of our approach. More precisely, we seek an inequality of the form $$
\frac{E}{c}\le G+aJ, $$
where $G$ is a fixed effective $\mathbb Q$-divisor satisfying $G\sim_{\mathbb Q}(1-a)L$, where $0\le a\le1, c, a\in {\Bbb Q}$, and $J$ is a basis-dominated b-divisor, possibly constructed as a finite join of such b-divisors  (see Definition \ref{admissible}). This yields
$
m_f(r,E)\le_{\mathrm{exc}}
(c+\epsilon)T_{f,L}(r).$
Thus, the essential task is to construct $G$ and $J$ so as to obtain the strongest possible bound. We refer to this framework as the {\it rank–excess} method.

The first part of the paper develops the basic method and demonstrates its effectiveness in two settings. We begin with a new proof of the Cartan–Nochka theorem for hyperplanes, without using Nochka weights.
The key observation is that the linear rank function is submodular. By exploiting the corresponding supermodularity of the excess, we construct rational coefficients $0\le w_i\le1$ and $b\ge0$ such that, with the fixed divisor $G=\sum_i w_iD_i$,
\[
E\le G+bR,
\qquad
\deg G+(n+1)b=2(N-n). \]
This leads to a new proof of the following theorem.
\begin{theorem}[Cartan--Nochka]\label{hypermain}
Let $D_1,\ldots,D_q$ be hyperplanes in $N$-subgeneral position in $\PP^n(\CC)$.
For every linearly nondegenerate holomorphic curve $f:\CC\to\PP^n(\CC)$ and $\epsilon>0$, we have
\begin{equation}\label{hypertruncated}
 (q-(2N-n+1))T_f(r)
 \exc \sum_{i=1}^qN_f^{[n]}(r,D_i)+{n(2N-n+1)\over 2}(\log^+T_f(r)+ (1+\epsilon)\log^+\log T_f(r)),\end{equation}
where $\exc$ means the inequality holds outside  a set of finite Lebesgue measure. 
\end{theorem}

The same rank–excess framework can be extended to hypersurfaces, although the linear-rank argument cannot be applied directly. Unlike the hyperplane case, the codimension function associated with hypersurface intersections need not be submodular. We overcome this difficulty by replacing the supermodularity argument with an incidence-theoretic estimate for the intersections of the hypersurfaces. This yields a modified fixed-divisor construction and an improved Second Main Theorem for hypersurfaces in subgeneral position.
For $n\ge2$, $N>n$, put
\begin{equation}\label{Bdefinition}
 B(n,N-n)=\min_{1\le k\le\lfloor n/2\rfloor}
 \left(N+1+k+\frac{n(N-n)}{k+1}\right).
\end{equation}  \begin{theorem}\label{combinedmain} Let $D_1,\ldots,D_q$ be  hypersurfaces in
$N$-subgeneral position in $\PP^n(\CC)$ with $n\ge 2$, and let
$f:\CC\to\PP^n(\CC)$ be an algebraically nondegenerate holomorphic curve.
Then, for every $\epsilon>0$, we have
\begin{equation}\label{combinedineq}
 \sum_i\frac{m_f(r,D_i)}{\deg D_i}
 \exc\bigl(B(n,N-n)+\epsilon\bigr)T_f(r).
\end{equation}
\end{theorem}
Note that for $n\ge2$ and $N>n$,
\begin{equation}\label{HLgap}
 B(n,N-n)\le
 \begin{cases}
 \frac32(2N-n+1)-\frac12-\frac{4(N-n)}{n+2},&n\text{ even},\\[2pt]
 \frac32(2N-n+1)-1-\frac{2(N-n)}{n+1},&n\text{ odd}.
 \end{cases}
\end{equation}
Thus, Theorem \ref{combinedmain}  improves the Heier–Levin bound \(\frac32(2N-n+1)\)    \cite[Theorem 1.9]{HeierLevin}. This improvement is obtained without the more elaborate intersection-theoretic machinery developed in the second part of the paper.

The second main contribution of this paper  is a refined approach that yields substantially stronger estimates, including the sharp Cartan–Nochka bound $(2N-n+1)$  for hypersurfaces in dimensions at most four. The principal difficulty lies in controlling the excess associated with codimension-two intersections, where the incidence-theoretic estimates alone are insufficient. To overcome this obstruction, we combine carefully constructed filtration-adapted bases with estimates for Samuel multiplicities and their mixed intersections on local surface resolutions. This allows the scheme-theoretic structure of the hypersurface intersections to enter directly into the construction of basis-dominated b-divisors.
More precisely, define
\begin{equation}\label{constant}
 K_{n,N-n}=n+1+\begin{cases}
 0,&N=n,\\
 2(N-n),&1\le n\le4,\ N\ge n+1,\\
 2(n+1)/5,&n\ge5,\ N=n+1,\\
 (n+2)(N-n)/3,&n\ge5,\ N\ge n+2.
 \end{cases}
\end{equation}
\begin{theorem}\label{main}
Let $D_1,\ldots,D_q$ be  hypersurfaces in
$N$-subgeneral position in $\PP^n(\CC)$, and let
$f:\CC\to\PP^n(\CC)$ be an algebraically nondegenerate holomorphic curve.
Then, for every $\epsilon>0$, we have
\begin{equation}\label{mainineq}
 \sum_{i=1}^q\frac{m_f(r,D_i)}{\deg D_i}
 \exc(K_{n,N-n}+\epsilon)T_f(r).
\end{equation}
\end{theorem}
For $n\le 4$, the constant in Theorem  \ref{main} equals $(2N-n+1)$, recovering the sharp Cartan–Nochka constant known for hyperplanes. For $n\ge 5$, the theorem provides explicit bounds that are particularly effective in low dimensions.
The key geometric estimate underlying Theorem \ref{main} is the following bound for the excess b-divisor. 
\begin{theorem}\label{excessmain}
Assume $n\ge4$, $q>N$, and that the $Q_1, \dots, Q_q$  are pairwise coprime, where $Q_j$ defines $D_j$ for $j=1, \dots, q$.
Then, for every $\epsilon>0$, 
\begin{equation}\label{excessbound}
 m_f(r, E) \exc (K_{n,N-n}-(n+1) +\epsilon) T_{f, L}(r).
\end{equation}
\end{theorem}
A finite component-selection argument proves Theorem~\ref{main} for arbitrary effective hypersurfaces.

The paper is organized as follows. Section ~\ref{decomp} develops the rank–excess decomposition and its description through critical partial flags. Section ~\ref{bases}  establishes the basis-domination criterion and the general estimates for the rank and excess b-divisors. Section ~\ref{hyperplanes}  gives a new proof of the Cartan–Nochka theorem without Nochka weights. Section \ref{optimized}  extends this approach to hypersurfaces through incidence-theoretic estimates and proves Theorem \ref{combinedmain}. Finally, Section \ref{samuel}--\ref{completion}  develop the refined filtration and the 2-dimensional Hilbert-Samuel multiplicity theory, proving Theorems \ref{main} and \ref{excessmain} and obtaining the corresponding higher-dimensional bounds.

\bigskip\noindent
{\bf Part I: Some preparations, the new proof of Nochka's theorem, and its generalization to hypersurfaces.}

\section{The rank--excess decomposition}\label{decomp}
\subsection{Degree normalization}
Write $d_i=\deg D_i$, choose a common multiple $d$, and replace $D_i$ by
$\widetilde D_i=(d/d_i)D_i$. All targets then belong to
$|L|$, where $L=\OO_{\PP^n}(d)$, and their supports are unchanged. Moreover,
\[
 \frac1d m_f(r,\widetilde D_i)=\frac1{d_i}m_f(r,D_i)+O(1),\qquad
 T_{f,L}(r)=dT_f(r)+O(1).
\]
Thus we may assume that all hypersurfaces have degree $d$, and we omit the tildes
henceforth. We may also assume $q>N$. Let $Q_1,\dots,Q_q$ be homogeneous polynomials of degree $d$ defining $D_1,\dots,D_q$, respectively. Throughout the paper, we put $h=N-n$ and assume that $f$ is algebraically nondegenerate, except in the hyperplane case, where linear nondegeneracy suffices.
\subsection{Ideal b-divisors and joins}
Let $X$ be a smooth projective variety.
According to Ru--Vojta \cite{RuVojta}, a Cartier b-divisor over $X$ is an equivalence class of pairs $(Y,F_Y)$, where $Y$ is a projective birational model of $X$ and $F_Y$ is a Cartier divisor on $Y$. The equivalence relation is generated by $(Y_1,F_{Y_1})\sim(Y_2,F_{Y_2})$ whenever $Y_1$ dominates $Y_2$ via $\varphi:Y_1\to Y_2$ over $X$ and $F_{Y_1}=\varphi^*F_{Y_2}$. We simply write $(Y, F_Y)$ as $F$.
A divisorial valuation over $X$ is the order of vanishing along a prime divisor on a smooth birational model over $X$. For a Cartier b-divisor $F$, its value $v(F)$ is the coefficient along the prime divisor corresponding to $v$, after pulling back $F$ to a common higher model. The Nevanlinna functions for $Y$ is defined through the birational model, but is independent of the model. The proximity function satisfies $m_f(r, F)\ge O(1)$ if $F$ is effective. Note that if $v(F_1)\ge v(F_2)$
for all divisorial valuation $v$, then $F_1-F_2$ is effective, so we get $m_f(r, F_1)\ge m_f(r, F_2)+O(1)$.

For a nonzero coherent ideal sheaf $\aa\subset\OO_X$, choose a
principalization $\pi:Y\to X$ with $Y$ smooth, and write
\[
 \aa\OO_Y=\OO_Y(-F_{\aa}),
\]
where $F_{\aa}$ is an effective Cartier divisor on $Y$. Denote  the $b$-divisor represented by $(Y, F_{\aa})$ by $Y_{\aa}$ and put $v(\aa):=v(Y_{\aa})$. In particular, for nonzero coherent ideal sheaves $\aa,\mathfrak b\subset\OO_X$,
\[
 Y_{\aa\mathfrak b}=Y_{\aa}+Y_{\mathfrak b}.
\]
The finite join of effective Cartier b-divisors is characterized by
\begin{equation}\label{join}
 v\left(\bigvee_\alpha F_\alpha\right)=\max_\alpha v(F_\alpha)
\end{equation}
for every divisorial valuation $v$ over $X$.
A further birational modification may be required to represent
this join by a Cartier divisor. The ${\Bbb Q}$-Cartier b-divisors are handled by clearing denominators.

\subsection{Rank, nullity, and active sets}
For a nonempty index set $S\subset\{1,\dots,q\}$ with nonempty intersection, put
\[
 V_S=\bigcap_{i\in S}\supp D_i,\qquad r(S)=\codim_{\PP^n}V_S,\qquad \operatorname{null}(S)=|S|-r(S),\qquad \aa_S=(Q_i:i\in S).
\]
We call $r(S)$ its rank and $\operatorname{null}(S)$ its nullity. Note that $r(S)=\operatorname{ht}(\aa_S)$, the height of the homogeneous ideal $\aa_S\subset\CC[X_0,\dots,X_n]$, since $V_S\ne\varnothing$.

\begin{lemma}[Nullity bound]\label{nullity}  Let $S\subset \{1, \dots, q\}$ be an index set. 
If $V_S\ne\varnothing$, then $0\le\operatorname{null}(S)\le h$. If $S\subseteq T$ and $V_T\ne\varnothing$, then $\operatorname{null}(S)\le\operatorname{null}(T)$. If moreover $|T\setminus S|=1$, then $\operatorname{null}(T)-\operatorname{null}(S)\in\{0,1\}$.
\end{lemma}
\begin{proof} 
Since $\aa_S$ is generated by $|S|$ elements, $r(S)\le|S|$. Subgeneral position gives $|S|\le N$. If $\operatorname{null}(S)>h$, extend $S$ to $T$ of size $N+1$. Then
\[
 |T\setminus S|=N+1-|S|\le n-r(S)=\dim V_S.
\]
Choose an irreducible component of $V_S$ of dimension $\dim V_S$. Since $|T\setminus S|\le\dim V_S$, the projective dimension theorem implies that its intersection with the hypersurfaces $D_i$, $i\in T\setminus S$, is nonempty. This contradicts $V_T=\varnothing$, so $\operatorname{null}(S)\le h$.

Finally, let $i\notin S$ and assume $V_{S\cup\{i\}}\ne\varnothing$. Intersecting with a hypersurface decreases the dimension by at most one, so $r(S)\le r(S\cup\{i\})\le r(S)+1$. Therefore,
\[
 \operatorname{null}(S\cup\{i\})-\operatorname{null}(S)=1-\bigl(r(S\cup\{i\})-r(S)\bigr)\in\{0,1\}.
\]
Applying this successively gives $\operatorname{null}(S)\le\operatorname{null}(T)$ whenever $S\subseteq T$ and $V_T\ne\varnothing$.
\end{proof}

Fix a divisorial valuation $v$ and put $A_t(v)=\{i:v(D_i)\ge t\}$ for $t>0$. For every nonempty $A_t(v)$, its common zero locus contains the center of $v$ on $\mathbb P^n$. We call $A_t, t>0$,  the {\it active sets}. Set $r(\varnothing)=\text{null}(\varnothing)=0$ and define
\[
 R_v=\int_0^\infty r(A_t(v))\,dt,\qquad
 e_{j,v}=\int_0^\infty\mathbf1_{\{\text{null}(A_t(v))\ge j\}}\,dt\quad(1\le j\le h).
\]
Denote by ${\mathbf 1}_I$ the characteristic function for $I \subset {\Bbb R}$, i.e. ${\mathbf 1}_I(a)=1$ if $a\in I$, and ${\mathbf 1}_I(a)=0$ otherwise.
It is important to note that $x=\int_0^\infty\mathbf1_{\{x\ge t\}}dt$ for $x\ge0$, which gives
\begin{equation}\label{layercake}
 \sum_i v(D_i)=\int_0^\infty|A_t(v)|\,dt
 =R_v+\int_0^\infty \text{null}(A_t(v))\,dt=R_v+\sum_{j=1}^he_{j,v}.
\end{equation}
Since $v(\aa_S)=\min_{i\in S}v(D_i)$, we have $v(\aa_S)\ge t$ if and only if $S\subseteq A_t(v)$. Thus $\text{null}(A_t(v))\ge j$ exactly when some $S$ with $\text{null}(S)\ge j$ satisfies $v(\aa_S)\ge t$: one direction follows by monotonicity, and the other by taking $S=A_t(v)$. Integrating gives
\[
 e_{j,v}=\max_{V_S\ne\varnothing,\ \text{null}(S)\ge j}v(\aa_S),
\]
with an empty maximum taken to be zero.
Define
\begin{equation}\label{ER}
 E=\sum_{j=1}^h\bigvee_{\substack{V_S\ne\varnothing\\\text{null}(S)\ge j}}Y_{\aa_S},\qquad R=D-E.
\end{equation}
An empty join is zero. Equation~\eqref{layercake} proves $R$ is effective, $v(R)=R_v$, and $v(E)=\int_0^\infty \text{null}(A_t(v))dt$.

\subsection{Critical partial flags}
\begin{definition}
A {\it critical partial flag} is a chain $\ff=(S_1\subsetneq\cdots\subsetneq S_\ell)$, with $1\le\ell\le h$ and $V_{S_\ell}\ne\varnothing$, such that each $S_j$ is minimal among sets containing $S_{j-1}$ and having nullity at least $j$, where $S_0=\varnothing$.
\end{definition}
By Lemma~\ref{nullity} and the minimality of $S_j$, we have $\text{null}(S_j)=j$, and hence $|S_j|=j+r(S_j)$. Put
\[
 K_{\ff}=\prod_{j=1}^\ell\aa_{S_j},\qquad
 F_{\ff}=Y_{K_{\ff}}=\sum_{j=1}^\ell Y_{\aa_{S_j}}.
\]
\begin{proposition}[Critical-flag identity]\label{flags}
One has $E=\bigvee_{\ff}F_{\ff}$.
\end{proposition}
\begin{proof}
Fix a divisorial valuation $v$. For any critical partial flag $\ff=(S_1,\ldots,S_k)$, we have $\operatorname{null}(S_j)=j$, so $v(\aa_{S_j})\le e_{j,v}$. Hence
\[
 v(F_{\ff})=\sum_{j=1}^k v(\aa_{S_j})
 \le\sum_{j=1}^h e_{j,v}=v(E).
\]
If $v(E)=0$, the desired equality follows.

Otherwise, put $\ell=\max\{j:e_{j,v}>0\}$. Since $e_{1,v}\ge\cdots\ge e_{\ell,v}>0$, the active sets satisfy
\[
 A_{e_{1,v}}(v)\subseteq\cdots\subseteq A_{e_{\ell,v}}(v).
\]
For each $1\le j\le\ell$, the maximum defining $e_{j,v}$ is attained by a set $S$ with $\operatorname{null}(S)\ge j$ and $v(\aa_S)=e_{j,v}$. Thus $S\subseteq A_{e_{j,v}}(v)$, and monotonicity of nullity gives
\[
 \operatorname{null}(A_{e_{j,v}}(v))\ge j.
\]
Starting with $S_0=\varnothing$, choose $S_j$ inductively to be minimal among subsets of $A_{e_{j,v}}(v)$ containing $S_{j-1}$ and having nullity at least $j$. Lemma~\ref{nullity} and minimality give $\operatorname{null}(S_j)=j$, and hence $S_{j-1}\subsetneq S_j$.

Every subset of $S_j$ is still contained in $A_{e_{j,v}}(v)$, so this minimality also holds among all sets containing $S_{j-1}$ and having nullity at least $j$. Moreover, $V_{S_\ell}$ is nonempty. Thus $\ff=(S_1,\ldots,S_\ell)$ is a critical partial flag.

Since $S_j\subseteq A_{e_{j,v}}(v)$, we have $v(\aa_{S_j})\ge e_{j,v}$. Together with the reverse inequality established above, this gives
\[
 v(F_{\ff})=\sum_{j=1}^{\ell}e_{j,v}
 =\sum_{j=1}^h e_{j,v}=v(E).
\]
Consequently, $v(E)=\max_{\ff}v(F_{\ff})$. Since $v$ was arbitrary, the claimed b-divisor identity follows.
\end{proof}
The maximizing flag may depend on $v$; this is why the join is essential.

\section{Basis growth, the rank and excess estimate}\label{bases}
\subsection{The birational Nevanlinna constant}
We recall the definition from \cite{RuVojta} and \cite{Vojta2023}. Let $X$ be a normal projective variety, $L$ a big line bundle, and $F$ an effective Cartier divisor. A triple $(m,V,\mu)$ is admissible if $m\in\mathbb Z_{>0}$, $V\subset H^0(X,L^m)$, $\dim V>1$, and $\mu\in\mathbb Q_{>0}$, and there exists a projective birational morphism $\pi:Y\to X$ such that, for every $y\in Y$, some basis $\mathcal B_y$ of $V$ satisfies
\begin{equation}\label{localgrowth}
 \Div(\pi^*\mathcal B_y)\ge\mu m\pi^*F
\end{equation}
on a Zariski-open neighborhood of $y$. Here $\Div(\mathcal B)=\sum_{s\in\mathcal B}\Div(s)$. Define
\begin{equation}\label{nevdef}
 \Nev(L,F)=\inf_{(m,V,\mu)}\frac{\dim V}{\mu},
\end{equation}
where the infimum is taken over all admissible triples and is $+\infty$ if none exist.

If an effective Cartier b-divisor $F$ is represented by a Cartier divisor $F_Y$ on a normal model $\pi:Y\to X$, we define $\Nev(L,F):=\Nev(\pi^*L,F_Y)$. This is independent of the model by birational invariance. For an effective $\mathbb Q$-Cartier b-divisor $F$, choose a positive integer $a$ such that $aF$ is a Cartier b-divisor and put $\Nev(L,F):=a^{-1}\Nev(L,aF)$. Then $\Nev(L,tF)=t\Nev(L,F)$ for every $t\in\mathbb Q_{>0}$. Moreover, $\Nev(L,0)=0$ if $h^0(X,L^m)>1$ for some $m>0$.

Theorem 8.2 in \cite{Vojta2023}  gives, for any algebraically non-degenerate holomorphic map $f: {\Bbb C}\rightarrow X$ and every $\epsilon>0$, 
\begin{equation}\label{RV}
 m_f(r,F)\exc\bigl(\Nev(L,F)+\epsilon\bigr)T_{f,L}(r).
\end{equation}

\begin{proposition}\label{finitebasis}
Let $F$ be an effective $\mathbb Q$-Cartier b-divisor over $X$, represented on a normal projective birational model $\pi:Y\to X$.  Suppose that, for $m$ big enough, there exist $c_{m}>0$ and finitely many bases $\mathcal B_{\alpha,m}$ of $H^0(Y,\pi^*L^{m})$ such that
\[
 \bigvee_\alpha\Div(\mathcal B_{\alpha,m})\ge c_{m}m h^0(Y,\pi^*L^{m}) F.
\]
Then
\[
 \Nev(L,F)\le\liminf_{m\to\infty}c_{m}^{-1}.
\]
\end{proposition}
\begin{proof}
The given inequality yields the local condition \eqref{localgrowth} for every rational $0<\mu<c_{m} h^0(Y,\pi^*L^{m})$. Hence $\Nev(L,F)\le h^0(Y,\pi^*L^{m}) /\mu$. Letting $\mu\uparrow c_{m} h^0(Y,\pi^*L^{m})$ gives $\Nev(L,F)\le c_{m}^{-1}$. The assertion follows by taking $\liminf_{m\to\infty}$.
\end{proof}
\begin{definition}\label{admissible}
Let $J$ be  an effective $\mathbb Q$-Cartier b-divisor  over $\PP^n$, represented on a normal projective birational model $\pi:Y\to\PP^n$. We say that $J$ is \emph{basis-dominated} with respect to $L$ if, for all sufficiently large positive integers $m$, there exist finitely many bases $\mathcal B_{\alpha,m}$ of $H^0(Y,\pi^*L^m)$  with $L={\mathcal O}_{\PP^n}(d)$ such that
\begin{equation}\label{basisad}
 \bigvee_\alpha\frac{\Div(\mathcal B_{\alpha,m})}{mh^0(\PP^n,L^m)}\ge(1-o(1))J.
\end{equation}
\end{definition}
By Proposition~\ref{finitebasis}, the fact that $J$ is basis-dominated  implies that $\Nev(L,J)\le1$. If $J$ is basis-dominated, then so is every effective $J'\le J$. The finite join of basis-dominated b-divisors is also basis-dominated: pass to a common model and take the union of the finite families of bases for all sufficiently large positive integers $m$.

The following formulated lemma gives a direct use of  the basis-dominated b-divisors to estimate the excess b-divisor $E$.
\begin{lemma}[Excess Estimate]\label{interpolationn} Let $\lambda_1,\lambda_2\in\mathbb Q_{\ge0}$, let $J$ and $E$ be effective $\mathbb Q$-Cartier b-divisors over $\PP^n$, and let $G$ be an effective $\mathbb Q$-divisor on $\PP^n$ with $G\sim_{\mathbb Q}\lambda_1 L$, where $L={\mathcal O}_{\PP^n}(d)$. Assume that $J$ is basis-dominated.
   If 
    \[
        E\le G+\lambda_2 J,
\]
then, for every $\epsilon>0$,  $m_f(r,E)\exc (\lambda_1+\lambda_2+\epsilon)T_{f, L}(r)$.\end{lemma}
\begin{proof} Since $J$ is basis-dominated, for $\epsilon>0$, $m_f(r, J) \exc (1+\epsilon/\lambda_2)T_{f, L}(r)$ due to the  Second Main Theorem \cite[Theorem 8.2]{Vojta2023}.
Hence, notice that $G\sim_{\mathbb Q}\lambda_1 L$ gives $T_f(r,G)=\lambda_1 T_{f, L}(r)+O(1)$,
\[
  m_f(r,E)
 \le  m_f(r,G)+\lambda_2 \,m_f(r,J)+O(1)\exc
 \lambda_1 T_{f,L}(r)+\lambda_2(1+\epsilon/\lambda_2)T_{f, L}(r) =(\lambda_1+\lambda_2 + \epsilon)T_{f, L}(r).
\]
\end{proof}
\begin{lemma}[Weighted interpolation]\label{threshold}
Let $w_i,b\ge0$ be rational numbers. If every active set $S$ satisfies
\[
 \text{null}(S)\le\sum_{i\in S}w_i+b\,r(S),
\]
then $E\le\sum_iw_iD_i+bR$. If instead $|S|\le\sum_{i\in S}w_i+b\,r(S)$ for every active set $S$, then $D\le\sum_iw_iD_i+bR$.
\end{lemma}
\begin{proof}
For every divisorial valuation $v$, integration over $t>0$ gives
\[
 v(E)\le\sum_iw_i\int_0^\infty\mathbf1_{\{i\in A_t(v)\}}\,dt+b\int_0^\infty r(A_t(v))\,dt
 =\sum_iw_i v(D_i)+b\,v(R).
\]
The assertion for $D$ follows in the same way from \eqref{layercake}.
\end{proof}
In particular, let $c>0$, $a\in\mathbb Q\cap[0,1]$, and $G=\sum_iw_iD_i$, where $w_i\in\mathbb Q_{\ge0}$ and $\sum_iw_i=1-a$. If
\[
 \frac{\text{null}(S)}c\le\sum_{i\in S}w_i+\frac a{n+1}r(S)
\]
for every $S$ with $V_S\ne\varnothing$, then Lemma~\ref{threshold} gives $ \frac Ec\le G+aJ_R,
$ where $J_R=R/(n+1)$.

\subsection{The rank estimate}
\begin{proposition}\label{parameter}
Let $P_1,\ldots,P_{n+1}$ be homogeneous polynomials of degree $d$, in $(n+1)$-variables, with no common zero in $\PP^n$, and let $\aa_1,\ldots,\aa_{n+1}\subset\CC[X_0,\ldots,X_n]$ be homogeneous ideals with $P_j\in\aa_j$ for $j=1, \dots, n+1$. Then ${1\over n+1}\sum_{j=1}^{n+1}Y_{\aa_j}$ is basis-dominated with respect to $L=\OO_{\PP^n}(d)$.
\end{proposition}
\begin{proof} Let 
\[
S=\mathbb C[X_0,\ldots,X_n],
\qquad
A=\mathbb C[P_1,\ldots,P_{n+1}].
\]
Since $P_1,\ldots,P_{n+1}$ have no common zero in $\PP^n$ and  $S$ is  Cohen--Macaulay, they form a regular sequence. Hence $S$ is a free module over $\CC[P_1,\dots,P_{n+1}]$.
Consequently, there exist homogeneous elements $H_1,\ldots,H_M\in S$ such that
\[
 \CC[X_0,\ldots,X_n]=\bigoplus_{\lambda=1}^M\CC[P_1,\ldots,P_{n+1}]H_\lambda.
\]
Note that $
H^0(\mathbb P^n,\mathcal O_{\mathbb P^n}(md))
\cong S_{md},$ where $S_{md}$  is  the degree-\(md\) homogeneous component of \(S\).
Taking the degree-\(md\) part of the graded direct-sum decomposition gives
\[
S_{md}
=
\bigoplus_{\lambda=1}^{M}
H_\lambda A_{md-\deg H_\lambda}.
\]
Because \(P_1,\ldots,P_{n+1}\) are algebraically independent, the monomials
$
P_1^{e_1}\cdots P_{n+1}^{e_{n+1}}, e_i\geq0,
$ form a \(\mathbb C\)-basis of \(A\). Each such monomial has degree
$
d(e_1+\cdots+e_{n+1}).$ 
Therefore, a basis for $S_{md}$ is precisely the collection satisfying
\[
\deg H_\lambda+d(e_1+\cdots+e_{n+1})=md.
\]
Denote by 
\begin{equation}\label{eq:param-basis}
 \mathcal B_m(P_\bullet)
 =
 \left\{
 H_\lambda P_1^{e_1}\cdots P_{n+1}^{e_{n+1}}:
 1\le\lambda\le M,\quad e_i\in\mathbb Z_{\ge0},\quad
 \deg H_\lambda+d(e_1+\cdots+e_{n+1})=md
 \right\}.
\end{equation}
Only indices $\lambda$ with $d\mid\deg H_\lambda$ occur in $\mathcal B_m(P_\bullet)$; denote their set by $\Lambda$. For $\lambda\in\Lambda$, put
\[
 m_\lambda=m-\frac{\deg H_\lambda}{d}=m+O(1).
\]
Since the $H_\lambda$ are fixed, $m_\lambda\ge0$ for all sufficiently large $m$. The basis elements corresponding to $\lambda$ are
\[
 H_\lambda P_1^{e_1}\cdots P_{n+1}^{e_{n+1}},
 \qquad e_i\in\mathbb Z_{\ge0},\quad e_1+\cdots+e_{n+1}=m_\lambda.
\]
Fix $j\in\{1,\dots,n+1\}$. By symmetry in $e_1,\dots,e_{n+1}$,
\[
 \sum_{e_1+\cdots+e_{n+1}=m_\lambda}e_j
 =
 \frac1{n+1}\sum_{e_1+\cdots+e_{n+1}=m_\lambda}(e_1+\cdots+e_{n+1}).
\]
Since $e_1+\cdots+e_{n+1}=m_\lambda$ and there are $\binom{m_\lambda+n}{n}$ such tuples, we obtain
\[
 \sum_{e_1+\cdots+e_{n+1}=m_\lambda}e_j
 =
 \frac{m_\lambda}{n+1}\binom{m_\lambda+n}{n}.
\]
Since the divisors of the $H_\lambda$ are effective, it follows that
\[
 \Div(\mathcal B_m(P_\bullet))
 \ge
 \frac1{n+1}
 \left(\sum_{\lambda\in\Lambda}m_\lambda\binom{m_\lambda+n}{n}\right)
 \sum_{j=1}^{n+1}\Div(P_j).
\]
On the other hand,
\[
 h^0(\PP^n,L^m)=\sum_{\lambda\in\Lambda}\binom{m_\lambda+n}{n}.
\]
Since $m_\lambda=m+O(1)$ uniformly in $\lambda\in\Lambda$, we obtain
\[
 \Div(\mathcal B_m(P_\bullet))
 \ge
 \left(\frac{m}{n+1}+O(1)\right)h^0(\PP^n,L^m)
 \sum_{j=1}^{n+1}\Div(P_j).
\]
By definition, $P_j\in\aa_j$ gives $\Div(P_j)\ge Y_{\aa_j}$. Dividing by $mh^0(\PP^n,L^m)$ therefore yields
\[
 \frac{\Div(\mathcal B_m(P_\bullet))}{mh^0(\PP^n,L^m)}
 \ge
 \frac1{n+1}(1-o(1))\sum_{j=1}^{n+1}Y_{\aa_j}.
\]
Thus ${1\over n+1} \sum_{j=1}^{n+1}Y_{\aa_j}$ is basis-dominated with respect to $L$.
\end{proof}
\begin{theorem}[Rank estimate]\label{rank}
The normalized rank divisor $J_R:=R/(n+1)$ is basis-dominated. In particular, $\Nev(L,R)\le n+1$, and thus,  for every $\epsilon>0$,
\[
 m_f(r,R)\exc(n+1+\epsilon)T_{f,L}(r).
\]
\end{theorem}

\begin{proof}
Fix a permutation $\sigma$, and put $I_j=(Q_{\sigma(1)},\ldots,Q_{\sigma(j)})\subset\CC[X_0,\ldots,X_n]$. Since the total projective intersection is empty, $\operatorname{ht}I_q=n+1$. The height increases by at most one when a generator is added, so the indices
$
 j_k=\min\{j:\operatorname{ht}I_j=k\}, 1\le k\le n+1,$
are well defined. Since $j\mapsto\operatorname{ht}I_j$ is nondecreasing and increases only by zero or one, we have
$
 \operatorname{ht}I_j=\#\{k:j_k\le j\}=\sum_{k=1}^{n+1}\mathbf1_{\{j_k\le j\}}.$

We choose $n+1$ forms $P_{\sigma,1},\ldots,P_{\sigma,n+1}$ forming a regular sequence in $\CC[X_0,\ldots,X_n]$, with
\[
 P_{\sigma,k}\in V_{\sigma,k}:=\operatorname{Span}_{\CC}(Q_{\sigma(1)},\ldots,Q_{\sigma(j_k)})
 \qquad(1\le k\le n+1).
\]
We construct these forms inductively. Suppose that the first $k-1$ elements have been chosen. Since $\CC[X_0,\ldots,X_n]$ is Cohen--Macaulay, every associated prime $\mathfrak p$ of $\CC[X_0,\ldots,X_n]/(P_{\sigma,1},\ldots,P_{\sigma,k-1})$ has height $k-1$. As $\operatorname{ht}I_{j_k}=k$, no such prime contains $I_{j_k}$. Thus $V_{\sigma,k}\cap\mathfrak p$ is a proper linear subspace of $V_{\sigma,k}$. There are only finitely many associated primes, so these proper subspaces cannot cover $V_{\sigma,k}$. We may therefore choose $P_{\sigma,k}$ outside all these primes. Its image is a nonzero divisor on the quotient, completing the induction. The resulting $n+1$ forms have no common zero in $\PP^n$. By Proposition~\ref{parameter},
\[
 \frac1{n+1}\sum_{k=1}^{n+1}Y_{(P_{\sigma,k})}
\]
is basis-dominated.

Now fix a divisorial valuation $v$, put $x_i=v(D_i)$, and choose $\sigma$ such that $x_{\sigma(1)}\ge\cdots\ge x_{\sigma(q)}$. Set $x_{\sigma(q+1)}=0$. Since $P_{\sigma,k}$ is a $\CC$-linear combination of $Q_{\sigma(1)},\ldots,Q_{\sigma(j_k)}$,
\[
 v(Y_{(P_{\sigma,k})})\ge x_{\sigma(j_k)}.
\]
Whenever $x_{\sigma(j)}>0$, the intersection $V(Q_{\sigma(1)},\ldots,Q_{\sigma(j)})$ contains the center of $v$ and has codimension $\operatorname{ht}I_j$ in $\PP^n$. If this intersection is empty, then $x_{\sigma(j)}=0$, and hence $x_{\sigma(j+1)}=0$ by the chosen ordering. Thus the definition of $R_v$ gives
\[
 \begin{aligned}
 R_v
 &=\sum_{j=1}^q\bigl(x_{\sigma(j)}-x_{\sigma(j+1)}\bigr)\operatorname{ht}I_j
 =\sum_{j=1}^q\bigl(x_{\sigma(j)}-x_{\sigma(j+1)}\bigr)\sum_{k=1}^{n+1}\mathbf1_{\{j_k\le j\}}
 =\sum_{k=1}^{n+1}\sum_{j=j_k}^q\bigl(x_{\sigma(j)}-x_{\sigma(j+1)}\bigr).
 \end{aligned}
\]
For each $k$, we have
\[
 \sum_{j=j_k}^q\bigl(x_{\sigma(j)}-x_{\sigma(j+1)}\bigr)
 =x_{\sigma(j_k)}-x_{\sigma(q+1)}
 =x_{\sigma(j_k)}.
\]
Hence
\[
 R_v=\sum_{k=1}^{n+1}x_{\sigma(j_k)}
 \le\sum_{k=1}^{n+1}v(Y_{(P_{\sigma,k})}).
\]
Since $v$ is arbitrary, we obtain the b-divisor inequality
\[
 \frac{R}{n+1}\le\bigvee_\sigma\left(\frac1{n+1}\sum_{k=1}^{n+1}Y_{(P_{\sigma,k})}\right).
\]
There are only finitely many permutations, and each term on the right is basis-dominated. Since finite joins and smaller effective b-divisors preserve basis-dominated property, $R/(n+1)$ is basis-dominated. Consequently, $\Nev(L,R)\le n+1$, and the proximity estimate follows from \eqref{RV}.
\end{proof}
Note that Proposition \ref{parameter} and Theorem \ref{rank} are essentially a reformulation of Ru's method (see \cite{Ru2004} and \cite{RuBook}). Also Theorem \ref{rank} recovers Ru's theorem \cite{Ru2004}.

\section{A rank--excess proof of the Cartan--Nochka theorem}\label{hyperplanes}
In this section, we give a new and simpler proof of Nochka's theorem for hyperplanes in $N$-subgeneral position, without using Nochka's weights. Here $d=1$ and the $Q_i$ are nonzero linear forms. Put $h=N-n$ and $C_{n,h}=n+1+2h=2N-n+1$. We may assume $q>C_{n,h}$. In particular, $q>N$, so the decomposition of Section~\ref{decomp} applies.

\subsection{Linear rank and the maximum-weight basis identity}
For every $S\subseteq\{1,\ldots,q\}$ for linear forms, 
$r(S)=\dim_{\CC}\operatorname{Span}(Q_i:i\in S)$.  Let $\mathcal A$ consist of the nonempty index sets $S\subset\{1, \dots, q\}$ with $V_S\ne\varnothing$, together with the empty set, for which we put $r(\varnothing)=\text{null}(\varnothing)=0$.
Every $S\in {\mathcal A}$ satisfies $0\le\text{null}(S)\le h$ by Lemma \ref{nullity}.
Moreover,
\begin{equation}\label{hypsubmod}
 r(S)+r(T)\ge r(S\cup T)+r(S\cap T).
\end{equation}
Indeed, the vector-space dimension formula applies to the two spans, and
the span indexed by $S\cap T$ is contained in their intersection.

Let $\mathcal B$ denote the collection of index sets of bases of the linear
forms. Every $B\in\mathcal B$ has cardinality $n+1$.
\begin{lemma}\label{hypgreedy}
For any nonnegative real numbers $x_1,\dots,x_q$, put $A_t(x)=\{i:x_i\ge t\}$ for $t>0$. Then
\begin{equation}\label{hypgreedyeq}
 \max_{B\in\mathcal B}\sum_{i\in B}x_i
 =\int_0^\infty r(A_t(x))\,dt.
\end{equation}
Consequently,
\begin{equation}\label{hypRjoin}
 R=\bigvee_{B\in\mathcal B}\sum_{i\in B}D_i.
\end{equation}
\end{lemma}
\begin{proof}
Order the indices so that the $x_i$ are nonincreasing, and choose each index whose form is linearly independent of the forms already chosen. The chosen indices form a set $B_*\in\mathcal B$. For every $t>0$, the forms indexed by $B_*\cap A_t(x)$ are linearly independent and span the forms indexed by $A_t(x)$. Indeed, every omitted form with index in $A_t(x)$ is a linear combination of previously chosen forms, whose indices also belong to $A_t(x)$. Hence $|B_*\cap A_t(x)|=r(A_t(x))$, and
\[
 \sum_{i\in B_*}x_i=\int_0^\infty|B_*\cap A_t(x)|\,dt=\int_0^\infty r(A_t(x))\,dt.
\]
For any $B\in\mathcal B$, linear independence gives $|B\cap A_t(x)|\le r(A_t(x))$. Integrating proves \eqref{hypgreedyeq}. Taking $x_i=v(D_i)$ gives $A_t(x)=A_t(v)$ and
\[
 \max_{B\in\mathcal B}\sum_{i\in B}v(D_i)=v(R).
\]
Since this holds for every divisorial valuation $v$, the definition of the join gives \eqref{hypRjoin}. 
\end{proof}
\subsection{A fixed divisor from submodularity}
The key equation in the hyperplanes case is the (\ref{hypsubmod}) which indicates that the rank function is submodular (or the negative of the rank function is supermodular).
\begin{definition}[Supermodularity]
Let \(T\) be a finite set, and denote by ${\mathcal T}$ the power set of $T$. A set function \(\psi: {\mathcal T}\to\mathbb R\) is called supermodular if
$
\psi(A)+\psi(B)
\le \psi(A\cup B)+\psi(A\cap B)$
 for every \(A,B\subseteq T\). 
Equivalently, supermodularity is characterized by the increasing marginal increments property:
$
\psi(A\cup\{i\})-\psi(A)
\le
\psi(B\cup\{i\})-\psi(B)$
whenever \(A\subseteq B\subseteq T\) and \(i\in T\setminus B\).
\end{definition} The supermodular function carries the following important property.
\begin{lemma} \label{supm}
Let \(T\) be a finite set and let \(\psi: {\mathcal T} \to\mathbb R\) be supermodular, with \(\psi(\varnothing)=0\). Fix any ordering $
T=\{t_1,\ldots,t_s\},$
and put $
T_j=\{t_1,\ldots,t_j\},$ $ T_0=\varnothing.$
Then 
\[
\sum_{t_j \in U} \left(\psi(T_j)-\psi(T_{j-1})\right)\ge\psi(U)
\quad\text{for every }U\subseteq T.
\]
Moreover,
\[
\sum_{j=1}^s \left(\psi(T_j)-\psi(T_{j-1})\right) =\psi(T).\]
If \(\psi\) is monotone, then \(\psi(T_j)-\psi(T_{j-1}) \ge 0\) for every $j=1,\ldots,s$.
\end{lemma}
\begin{proof} Fix \(U\subseteq T\). For each \(j\) such that \(t_j\in U\), the increasing marginal increments property gives
$
\psi(U\cap T_j)-\psi(U\cap T_{j-1})
\le \psi(T_j)-\psi(T_{j-1}),$
 since \(U\cap T_{j-1}\subseteq T_{j-1}\). When \(t_j\notin U\), the left-hand increment is zero. Therefore, summing over \(j=1,\ldots,s\) yields
\[
\begin{aligned}
\psi(U)
&=\sum_{j=1}^s
\bigl(\psi(U\cap T_j)-\psi(U\cap T_{j-1})\bigr) \le
\sum_{t_j\in U}
\bigl(\psi(T_j)-\psi(T_{j-1})\bigr).
\end{aligned}
\]
The identity
$
\sum_{j=1}^s
\bigl(\psi(T_j)-\psi(T_{j-1})\bigr)=\psi(T)$
follows by telescoping and \(\psi(\varnothing)=0\). Finally, if \(\psi\) is monotone, then
\[
\psi(T_j)-\psi(T_{j-1})\ge0
\]
for every \(j=1,\ldots,s\).
\end{proof}
\begin{lemma}\label{hypweights}
There are rational numbers $b\ge0$ and $0\le w_j\le1$ such that
\begin{equation}\label{hypweightcost}
 \sum_{j=1}^q w_j+(n+1)b=2h
\end{equation}
and, for every  $S\in {\mathcal A}$,
\begin{equation}\label{hypweightthreshold}
 \text{null}(S)\le\sum_{i\in S}w_i+br(S).
\end{equation}
\end{lemma}
\begin{proof}
For $h=0$ take all coefficients zero. Assume $h>0$, include the empty
set among the nonspanning sets, and define
\[
 b=\min_{r(S)<n+1}\frac{2h-\text{null}(S)}{n+1-r(S)},\qquad
 c=2h-(n+1)b.
\]
From Lemma \ref{nullity}, $\text{null}(S)\leq h$, so $b>0$; the empty set gives $b\le2h/(n+1)$ and
thus $c\ge0$. Choose a minimizing set $T$ and put
$\phi(S)=|S|-(1+b)r(S)$ for all $S$.
Then
\begin{equation}\label{hypmaxphi}
 \phi(S)\le c=\phi(T)\quad(r(S)<n+1),\qquad
 b(n+1-r(T))=2h-\text{null}(T)\ge h.
\end{equation}
By \eqref{hypsubmod}, $\phi$ is supermodular. However,  it need not to be monotone. We 
 make a monotone supermodular function on subsets of \(T\) as follows: 
Define, for every $U\subseteq T$,
$
\psi(U):=\max_{V\subseteq U}\phi(V),$  $\psi$  has four useful properties:
(i)  \(\psi(U)\ge0\), because \(V=\varnothing\) is allowed; (ii) It is monotone, because enlarging \(U\) enlarges the collection over which we maximize;
(iii)  \(\psi(\varnothing)=0\) and \(\psi(T)=c\); (iv) It is supermodular.
For the last property, choose \(V\subseteq U\) and \(V'\subseteq U'\) attaining the respective maxima. Then
\[
\begin{aligned}
\psi(U)+\psi(U')
&=\phi(V)+\phi(V')
\le\phi(V\cup V')+\phi(V\cap V') \le\psi(U\cup U')+\psi(U\cap U').
\end{aligned}
\]
Moreover, adding one index increases \(\psi\) by at most one:
\[
0\le\psi(U\cup\{i\})-\psi(U)\le1.
\]
To see the upper bound, a maximizing subset either omits \(i\), or is \(V\cup\{i\}\). In the latter case,
\[
\phi(V\cup\{i\})-\phi(V)
=1-(1+b)\bigl(r(V\cup\{i\})-r(V)\bigr)\le1.
\]
Now order \(T=\{t_1,\ldots,t_s\}\), let
$
T_j=\{t_1,\ldots,t_j\},$ and define
\[
w_{t_j}=\psi(T_j)-\psi(T_{j-1}),
\qquad w_i=0\quad(i\notin T).
\]
By Lemma \ref{supm}, we have \(0\le w_i\le1\), and 
$
\sum_iw_i=\psi(T)=c.$
Therefore,
$
\sum_iw_i+(n+1)b=2h.$ Furthermore,  Lemma \ref{supm} gives 
\begin{equation}\label{inc}
w(U):=\sum_{i\in U}w_i\ge\psi(U)\ge\phi(U)
\qquad(U\subseteq T).
\end{equation}

The above inequality only holds for all $U$ which is a subset of $T$.
Now we  verify the inequality for every  \(S\in {\mathcal A}\).
There are two cases.
If \((S\cup T)\in {\mathcal A}\), supermodularity gives
\[
\phi(S)+\phi(T)
\le\phi(S\cup T)+\phi(S\cap T).
\]
Since \(\phi(T)=c\) and \(\phi(S\cup T)\le c\),
\[
\phi(S)\le\phi(S\cap T)\le w(S\cap T)=w(S).
\]
If \((S\cup T)\not\in {\mathcal A}\), then
\[
n+1=r(S\cup T)\le r(S)+r(T),
\]
so \(r(S)\ge n+1-r(T)\). Consequently,
\[
\begin{aligned}
\phi(S)
&=\operatorname{null}(S)-br(S)
\le h-b(n+1-r(T))=\operatorname{null}(T)-h
\le0\le w(S).
\end{aligned}
\]
Thus, in both cases, $
\phi(S)\le w(S), $
which is exactly
$
\operatorname{null}(S)\le\sum_{i\in S}w_i+br(S).$
 \end{proof}

Set $G=\sum_iw_iD_i$, with the coefficients constructed above. Lemma~\ref{threshold} gives
\begin{equation}\label{hypfixed}
 E\le G+bR,\qquad \deg G+(n+1)b=2h.
\end{equation}
Assume $h>0$ and put $a=(n+1)b/2h$ and $G_0=G/2h$. Then $0\le a\le1$, $G_0\sim_{\mathbb Q}(1-a)L$, and $E/2h\le G_0+aJ_R$. By Theorem~\ref{rank}, $J_R=R/(n+1)$ is basis-dominated. Applying Lemma~\ref{interpolationn} to $E/2h$ with $\lambda_1=1-a$ and $\lambda_2=a$ gives
\[
 m_f(r,E)\exc(2h+\epsilon)T_{f,L}(r).
\]
When $h=0$, we have $E=0$.

However, the following direct analytic argument supplies the
weaker linear-nondegeneracy hypothesis and the truncated conclusion, without directly using Theorem \ref{rank} and Lemma~\ref{interpolationn}.

We state Cartan's general Second Main Theorem. Choose a reduced representation $F=(f_0,\ldots,f_n)$ of $f$.
Normalize the forms so that $|Q_i(F)|\le\|F\|$, and put
\[
 \lambda_i(f(z))=\log\frac{\|F(z)\|}{|Q_i(F(z))|},\quad
 \lambda_R=\max_{B\in\mathcal B}\sum_{i\in B}\lambda_i,\quad
 \lambda_E=\sum_i\lambda_i-\lambda_R.
\]
On a common model representing $R$ and $E$, the functions $\lambda_R$ and $\lambda_E$ are Weil functions for these divisors, up to bounded functions.
Let $W=\det(f_j^{(k)})_{0\le k,j\le n}$ and let $N_W$ count its zeros. 
\begin{theorem}[Cartan's general Second Main Theorem, see \cite{Ru97} or Theorem A.5.1.3 in \cite{RuBook}]\label{cartanbasis}
 Let $f:\CC\to\PP^n(\CC)$ be a   linearly nondegenerate holomorphic curve, and  let $D_1, \dots, D_q$ be hyperplanes in $\PP^n(\CC)$. Then, for every $\epsilon>0$, 
\begin{equation}\label{cartanW} 
 \int_0^{2\pi}\lambda_R(f(re^{\sqrt{-1}\theta}))\frac{d\theta}{2\pi}
 +N_W(r)\exc (n+1)T_f(r)+ {n(n+1)\over 2} (\log T_f(r)+(1+\epsilon)\log^+  \log T_f(r)). \end{equation}
\end{theorem}
From \eqref{hypfixed}, we get  $D-G\le(1+b)R$ and $\sum_i a_i-(1+b)(n+1)=q-C_{n,h}$, where $a_i:=1-w_i$. Note that $G=\sum_iw_iD_i$ so $D-G=\sum_i a_i D_i$. 
Hence, by  applying Theorem \ref{cartanbasis}, we get
$$ \sum_i a_i m_f(r,D_i) \le (1+b)m_f(r,R)+O(1) \le (1+b)(n+1)T_f(r)
-(1+b)N_W(r)+ (1+b)  {n(n+1)\over 2} S_f(r),$$
where $S_f(r) =   \log T_f(r)+(1+\epsilon)\log^+  \log T_f(r)$ outside a set of finite measure. Equivalently, by the First Main Theorem, also noticing that  $(1+b)  {n(n+1)\over 2} \le 
{1\over 2}(n(n+1)+2nh)={1\over 2}nC_{n,h}$,
\[
 (q-C_{n,h})T_f(r) =(\sum_i a_i-(1+b)(n+1))T_f(r)
\le
\sum_i a_iN_f(r,D_i)
-(1+b)N_W(r)+  {1\over 2} nC_{n,h}S_f(r).
\]

At a point $z\in\CC$, put $\mu_i=\operatorname{ord}_zQ_i(F)$ and
$k_i=(\mu_i-n)_+$. For every $t>0$, the set $S_t=\{i:k_i\ge t\}$ is nonspanning, since $Q_i(F(z))=0$ for every $i\in S_t$. Thus Lemma~\ref{hypweights} gives $\sum_{i\in S_t}a_i\le(1+b)r(S_t)$. Integrating and applying Lemma~\ref{hypgreedy} with $x_i=k_i$, we obtain
\[
 \sum_i a_i k_i
 =\int_0^\infty\sum_{i\in S_t}a_i\,dt
 \le(1+b)\int_0^\infty r(S_t)\,dt
 =(1+b)\max_{B\in\mathcal B}\sum_{i\in B}k_i.
\]
For each basis $B$, use its linear forms as coordinates.
Every entry in the $i$th Wronskian column is divisible by
$(\zeta-z)^{(\mu_i-n)_+}$, since the derivative order is at most $n$.
The determinant changes only by a nonzero constant under this coordinate
change, so
\[
 \operatorname{ord}_zW\ge\max_{B\in\mathcal B}\sum_{i\in B}(\mu_i-n)_+.
\]
Integrating the resulting local inequality gives
\[
 \sum_i a_iN_f(r,D_i)-(1+b)N_W(r)
 \le\sum_i a_iN_f^{[n]}(r,D_i)
 \le\sum_iN_f^{[n]}(r,D_i),
\] which proves \eqref{hypertruncated}.

\section{The improvement of Heier--Levin's result}\label{optimized} To deal with the hypersurfaces, 
we  retain the original $D=E+R$ and construct another fixed divisor
controlling $E$.  We follow exactly the argument in the hyperplane case to improve the Heier--Levin's bound. However, to get the sharp bound for ${\Bbb P}^4$, it is much more complicated, which involves the Samuel packing, and the more choices of the basis-dominated. Its proof will be deferred to the second part of the paper. 

 Our proof here will mimic the hyperplane case. However, the sub-modular property of the rank function is no longer true in the hypersurface case. Nevertheless, we still have the following version:
Assume that all $D_i$ have degree $d$ and that $q>N$. Again, let $\mathcal A$ consist of the nonempty index sets $S\subset\{1, \dots, q\}$ with $V_S\ne\varnothing$, together with the empty set, for which we put $r(\varnothing)=\text{null}(\varnothing)=0$.
\begin{lemma}\label{cutoffincidence}
If $S,T\in\mathcal A$ and $r(S)+r(T)\le n$, then
\begin{equation}\label{cutoffoverlap}
 S\cup T\in\mathcal A,\qquad
 r(S\cup T)\le r(S)+r(T),\qquad
 |S\cap T|\ge\text{null}(S)+\text{null}(T)-h.
\end{equation}
\end{lemma}
\begin{proof}
Choose maximal-dimensional irreducible components of $V_S$ and $V_T$. Since their dimensions sum to at least $n$, their intersection is nonempty and has dimension at least $n-r(S)-r(T)$. This proves the first two assertions. Lemma~\ref{nullity} gives
\[
 |S|+|T|-|S\cap T|=|S\cup T|
 \le h+r(S\cup T)\le h+r(S)+r(T),
\]
which yields the claimed lower bound for $|S\cap T|$.
\end{proof}
We have the following lemma which is  similar to the Lemma \ref{hypweights} above,
\begin{lemma}\label{supmg}
Assume $n\ge2$, $h>0$, $q>N$, and $1\le k\le\lfloor n/2\rfloor$, and put $b=h/(k+1)$. For $S\in\mathcal A$, define $\phi(S)=\operatorname{null}(S)-br(S)=|S|-(1+b)r(S)$, and choose $T\in\mathcal A$ maximizing $\phi$. Set
\begin{equation}\label{cutoffw}
 w=\begin{cases}
 0,&\phi(T)=0,\\[2pt]
 \min\{1,(h-b)/\operatorname{null}(T)\},&\phi(T)>0.
 \end{cases}
\end{equation}
Then, for every $S\in\mathcal A$,
\begin{equation}\label{cutoffweighted}
 \operatorname{null}(S)\le w|S\cap T|+br(S).
\end{equation}
\end{lemma}
\begin{proof}
Since $\varnothing\in\mathcal A$ and $\phi(\varnothing)=0$, the maximum is nonnegative. If $\phi(T)=0$, then $\operatorname{null}(S)\le br(S)$ for every $S\in\mathcal A$, proving the assertion. Assume $\phi(T)>0$. Since $\operatorname{null}(T)\le h$ and $b=h/(k+1)$, we have
\[
 0<\operatorname{null}(T)-br(T)\le h-br(T),
\]
and hence $1\le r(T)\le k$.

The case $S=\varnothing$ is immediate. If $r(S)+r(T)\ge n+1$, then
\[
 r(S)\ge n+1-r(T)\ge n+1-k\ge k+1,
\]
so $br(S)\ge h\ge\operatorname{null}(S)$, proving \eqref{cutoffweighted}.

It remains to consider $S\ne\varnothing$ with $r(S)+r(T)\le n$. Lemma~\ref{cutoffincidence} gives $\phi(S\cup T)\ge\phi(S)+\phi(T)-|S\cap T|$. By maximality of $\phi(T)$,
\[
 \operatorname{null}(S)\le|S\cap T|+br(S).
\]
If $\operatorname{null}(T)\le h-b$, then $w=1$, and this is the required inequality. Otherwise, $0<w<1$ and $w\operatorname{null}(T)=h-b$. The Lemma~\ref{cutoffincidence} gives
\[
\begin{aligned}
 \operatorname{null}(S)-w|S\cap T|
 &\le(1-w)\operatorname{null}(S)+w(h-\operatorname{null}(T))\\
 &\le(1-w)h+w(h-\operatorname{null}(T))\\
 &=h-w\operatorname{null}(T)=b\le br(S).
\end{aligned}
\]
This proves \eqref{cutoffweighted}.
\end{proof}
Let $G:=w\sum_{i\in T}D_i$.
\. By Lemma~\ref{supmg},
\[
 \operatorname{null}(S)\le w|S\cap T|+br(S)\qquad(S\in\mathcal A).
\]
Applying Lemma~\ref{threshold} gives $E\le G+bR$. Note that  $G\sim_{\mathbb Q}gL$, where $g=w|T|$. If $\phi(T)=0$, then $w=0$ and $g=0$. Otherwise, $r(T)\le k$, and
\[
 g=w(r(T)+\operatorname{null}(T))
 =wr(T)+\min\{\operatorname{null}(T),h-b\}\le k+h-b.
\]
Since $bR=(n+1)bJ_R$ and $J_R$ is basis-dominated, Lemma~\ref{interpolationn} with $\lambda_1=g$ and $\lambda_2=(n+1)b$ gives
\[
 m_f(r,E)\exc\bigl(g+(n+1)b+\epsilon\bigr)T_{f,L}(r)
 \le\bigl(h+k+nb+\epsilon\bigr)T_{f,L}(r).
\]
By combining  the above estimate  with Theorem \ref{rank}, we prove that, for   $n\ge2$ and $h>0$, \[
 m_f(r,D)\exc
 \bigl(n+1+h+k+\tfrac{nh}{k+1}+\epsilon\bigr)T_{f,L}(r)
\]
for every $1\le k\le\lfloor n/2\rfloor$.
 By letting
 $$B(n,h): =\min_{1\le k\le\lfloor n/2\rfloor}  \bigl(n+1+h+k+\tfrac{nh}{k+1}\big), $$
 we proved the following theorem:
 \begin{theorem}\label{optimizedmain}
Let $f: \CC \rightarrow \PP^n$ be an  algebraically non-degenerate  holomorphic map. Let $D_1, \dots, D_q$ be hypersurfaces in $N$-subgeneral position with $N\ge n$. Then,  for every $\epsilon>0$,
\begin{equation}\label{optimizedineq}
 \sum_i\frac{m_f(r,D_i)}{\deg D_i}
 \exc(B(n,h)+\epsilon)T_f(r).
\end{equation}
\end{theorem}
It is easy to verify, with $h=N-n$,
 that $$B(n,h)\le\begin{cases}
 \frac32(2N-n+1)-\frac12-\frac{4(N-n)}{n+2},&n\text{ even},\\[2pt]
 \frac32(2N-n+1)-1-\frac{2(N-n)}{n+1},&n\text{ odd},
 \end{cases}$$
so the above theorem gives an improvement of  the bound $\frac32(2N-n+1)$ in the hypersurface case of \cite[Theorem~1.9]{HeierLevin}.

\bigskip
\noindent{\bf Part II: The sharp result in $\PP^4$ and the explicit bound for general $n$}.

\bigskip
The rest of the paper is devoted to proving Theorem \ref{main}.

\section{Filtrations and Samuel intersection estimates for hypersurfaces}\label{samuel}
\subsection{Beta constants and filtration-adapted bases}
Let $\pi:Y\to\PP^n$ be a smooth projective birational model on which $F$ is represented by a nonzero effective $\mathbb Q$-divisor, and put $H=\pi^*L$. Define
\begin{equation}\label{beta}
 \beta_H(F)=\frac1{H^n}\int_0^\infty\vol(H-tF)\,dt.
\end{equation}
When $F$ is an effective Cartier divisor, we have
\[
 \beta_H(F)=\lim_{m\to\infty}\frac{\sum_{j\ge1}h^0(Y,mH-jF)}{m\,h^0(Y,mH)}.
\]
see \cite{Vojta2023}. Choose a basis $\mathcal B_m$ of $H^0(Y,mH)$ adapted to the filtration $\{H^0(Y,mH-jF)\}_{j\ge0}$. Then
\[
 \Div(\mathcal B_m)\ge\bigl(\sum_{j\ge1}h^0(Y,mH-jF)\big)F.
\]
Consequently, we have
\begin{lemma}\label{filtrationbase}
For every rational $0<b\le\beta_H(F)$, the b-divisor $bF$ is basis-dominated with respect to $L$.
\end{lemma} 
For a $\mathbb Q$-divisor $F$, choose a positive integer $a$ such that $aF$ is Cartier and apply the Cartier case to $aF$ with coefficient $b/a$, using $\beta_H(aF)=\beta_H(F)/a$.

\begin{lemma}\label{nefbeta}
Assume $n\ge2$, $F$ is an effective $\mathbb Q$-divisor, $H-F$ is nef, and $\pi(\supp F)$ has codimension at least two. Put
\[
 x(F)=-\frac{H^{n-2}F^2}{H^n}.
\]
Then $0\le x(F)\le1$ and
\begin{equation}\label{betabound}
 \beta_H(F)\ge\frac{3-x(F)}{n+1}.
\end{equation}
If $\pi(\supp F)$ has codimension at least three in $\PP^n$, then $x(F)=0$.
\end{lemma}
\begin{proof}
Set $M=H-F$. Since $\pi_*F=0$, the projection formula gives $H^{n-1}F=0$. Thus
\[
 H^{n-1}M=H^n,\quad H^{n-2}M^2=(1-x(F))H^n,\quad H^{n-2}MF=x(F)H^n.
\]
Nefness of $H,M$ and effectivity of $F$ show that the last two numbers are nonnegative. For $0\le t\le1$, $H-tF=(1-t)H+tM$ is nef, and hence
\begin{align*}
 \beta_H(F)&\ge\frac1{H^n}\int_0^1((1-t)H+tM)^n\,dt\\
 &=\frac1{n+1}\sum_{k=0}^n\frac{H^{n-k}M^k}{H^n}
 \ge\frac{1+1+(1-x(F))}{n+1}.
\end{align*}
Here $\binom nk\int_0^1(1-t)^{n-k}t^kdt=1/(n+1)$. If $\pi(\supp F)$ has codimension at least three, then $\pi_*(F^2)=0$, since $F^2$ is represented by a cycle supported on $\supp F$. The projection formula gives $H^{n-2}F^2=0$, hence $x(F)=0$.
\end{proof}
\subsection{Multiplicity and localization} We first recall some basic facts about Samuel multiplicities; see \cite{Fulton} or \cite[Chapter 17]{HunekeSwanson}. Let $(A,\mathfrak m)$ be a Noetherian local ring of dimension $s$, and let $I$ be an $\mathfrak m$-primary ideal. Its \emph{Hilbert--Samuel multiplicity} $e_A(I)$ is defined by, for sufficiently large $k$, 
\[
 \operatorname{length}_A(A/I^k)=\frac{e_A(I)}{s!}k^s+O(k^{s-1}).
\]
If $I\subseteq J$ are $\mathfrak m$-primary ideals, then $e_A(I)\ge e_A(J)$. If $A$ is Cohen--Macaulay and $I$ is a parameter ideal, then $e_A(I)=\operatorname{length}_A(A/I)$. When $\dim A=2$, the mixed multiplicity $e_A(I,J)$ is characterized by
\begin{equation}\label{mixed}
 e_A(I^rJ^s)=r^2e_A(I)+2rs\,e_A(I,J)+s^2e_A(J)
\end{equation}
for positive integers $r,s$. These facts are standard; see \cite{HunekeSwanson,Matsumura}.

Let $I$ be a homogeneous ideal of the homogeneous coordinate ring
$
\mathbb C[X_0,\dots,X_n].$
Its zero locus is $
V(I)\subset \mathbb P^n$. Assume that $
\operatorname{codim}_{\mathbb P^n}V(I) \ge 2,$ define its codimension-two Samuel cycle and normalized mass by
\begin{equation}\label{samuelcycle}
 Z_I=\sum_{\substack{Z\subset V(I)\\\codim Z=2}}
 e_{\OO_{\PP^n,\eta_Z}}(I\OO_{\PP^n,\eta_Z})[Z],
 \qquad x_I=\frac{\deg Z_I}{d^2},
\end{equation}
where $\eta_Z$ is  a generic point  of $Z$. At \(\eta_Z\), the localized ideal $I\OO_{\PP^n,\eta_Z}$ is either primary to the maximal ideal or the unit ideal. We set the Samuel multiplicity of the unit ideal equal to zero.

Let $I_1,\ldots,I_\ell$ be ideal sheaves generated by degree-$d$ homogeneous polynomials,  each with base codimension at least two. On a common smooth principalization  $\pi: Y\rightarrow \PP^n$, put
\[
 H=\pi^*\OO_{\PP^n}(d),\quad I_i\OO_Y=\OO_Y(-F_i),\quad
 x_{ij}=-\frac{H^{n-2}F_iF_j}{H^n},\quad x_i=x_{ii},\quad Q=\sum_{i,j}x_{ij}.
\]
\begin{proposition}\label{localintersection}
Let $m_Z(I_i,I_j):=e_{\OO_{\PP^n,\eta_Z}}(I_i\OO_{\PP^n,\eta_Z},I_j\OO_{\PP^n,\eta_Z})$. Then, as an equality of codimension-two intersection classes,
\begin{equation}\label{pushforward}
 -\pi_*(F_iF_j)=\sum_Zm_Z(I_i,I_j)[Z],\qquad
 x_{ij}=\frac1{d^2}\sum_Zm_Z(I_i,I_j)\deg Z.
\end{equation}
Moreover,
\begin{equation}\label{CS}
 x_i=x_{I_i},\quad 0\le x_i\le1,\quad
 0\le x_{ij}\le\sqrt{x_ix_j},\quad
 Q\le\left(\sum_i\sqrt{x_i}\right)^2.
\end{equation}
\end{proposition}

\begin{proof}
Fix $Z$, $\OO_{\PP^n,\eta_Z}$ is a two-dimensional regular local ring with residue field $\kappa(\eta_Z)$. Localization of the principalization gives a regular surface $Y_Z\to\operatorname{Spec}\OO_{\PP^n,\eta_Z}$.
\[
\begin{tikzcd}
Y_Z=Y\times_{\mathbb P^n} \operatorname{Spec}\OO_{\PP^n,\eta_Z}
  \arrow[r,"g_Z"] \arrow[d,"\pi_Z"']
& Y \arrow[d,"\pi"]\\
\operatorname{Spec}\OO_{\PP^n,\eta_Z} \arrow[r,"\iota_Z"']
& \mathbb P^n
\end{tikzcd}
\]
Let \(D_{i,Z}\) be the effective divisor determined by
\begin{equation}\label{local}
I_i\OO_{\PP^n,\eta_Z}\cdot\mathcal O_{Y_Z}
=\mathcal O_{Y_Z}(-D_{i,Z}).
\end{equation}
Note that $g_Z^*F_i=D_{i,Z}$. Each localized ideal $I_i\OO_{\PP^n,\eta_Z}$ is either the unit ideal or primary to the maximal ideal of \(\OO_{\PP^n,\eta_Z}\), because \(V(I_i)\) has codimension at least two. Accordingly \(D_{i,Z}=0\) in the former case. In the latter case, the zero locus of $I_i\OO_{\PP^n,\eta_Z}$ in $\operatorname{Spec}\OO_{\PP^n,\eta_Z}$ consists only of the closed point corresponding to $\eta_Z$. Thus every irreducible component of $D_{i,Z}$ maps to that closed point. Those components are called the {\it exceptional curves}. In other words, we can write
\[
D_{i,Z}=\sum_\alpha c_\alpha E_\alpha,
\]
where each \(E_\alpha\subset Y_Z\) is an irreducible curve contracted by \(\pi_Z\) to the closed point corresponding to \(\eta_Z\). $D_{i,Z},D_{j,Z}$ are supported on curves lying over that point—the exceptional curves. Intersection numbers are computed by taking the degrees of the corresponding zero-cycles over $\kappa(\eta_Z)$. That is, if its intersection class is represented by a zero-cycle
$
D_{i,Z}\cdot D_{j,Z}=\sum_p m_p[p].$ 
For simplicity and without the danger of confusion, we also write $
D_{i,Z}\cdot D_{j,Z}$ as $\deg_{\kappa(\eta_Z)}(D_{i,Z}\cdot D_{j,Z})$ where 
\[\deg_{\kappa(\eta_Z)}(D_{i,Z}\cdot D_{j,Z})
=\sum_p m_p[\kappa(p):\kappa(\eta_Z)].
\]

The surface multiplicity formula is $e_A(I)=-D_I^2$; see \cite{Lipman}. Apply this formula to $I_i\OO_{\PP^n,\eta_Z}$, $I_j\OO_{\PP^n,\eta_Z}$, and their product, and use \eqref{mixed} with $r=s=1$. We obtain
\[
 m_Z(I_i,I_j)=-(D_{i,Z}\cdot D_{j,Z})
\]
If an ideal is a unit, its divisor is zero and the formula still holds.

Intersection with Cartier divisors commutes with flat localization. By the definition of proper pushforward, we have
\[
 \operatorname{coeff}_{[Z]}\pi_*(F_iF_j)=(D_{i,Z}\cdot D_{j,Z})=-m_Z(I_i,I_j).
\]
Equivalently, one can use the codimension-two Segre-class formula and polarize; see \cite[Sections 4.2--4.3]{Fulton}. The projection formula and $H^n=d^n$ give the second identity in \eqref{pushforward}.

Let $E_{1,Z},\ldots,E_{s,Z}$ be the irreducible exceptional curves of $\pi_Z:Y_Z\to\operatorname{Spec}\OO_{\PP^n,\eta_Z}$. Then $\operatorname{Exc}(\pi_Z)=\bigcup_{a=1}^s E_{a,Z},$ and each $E_{a,Z}$ is contracted to the closed point $\mathfrak m_{\eta_Z}$ of $\operatorname{Spec}\OO_{\PP^n,\eta_Z}$.
Put \(\mathcal V_Z:=\bigoplus_{a=1}^{s}\mathbb R E_{a,Z}\).
By the Hodge index theorem \cite[Theorem~10.1]{Kollar2013}, the intersection matrix \((E_{a,Z}\cdot E_{b,Z})_{a,b=1}^{s}\) is negative definite. Thus
\[
 \langle U,V\rangle_Z=-\frac{\deg Z}{d^2}(U\cdot V)
\]
is an inner product on the real span of the exceptional curves. Put
\begin{equation}\label{xijZ}
 x_{ij,Z}:=\frac{\deg Z}{d^2}m_Z(I_i,I_j)
 =-\frac{\deg Z}{d^2}(D_{i,Z}\cdot D_{j,Z})
 =\langle D_{i,Z},D_{j,Z}\rangle_Z.
\end{equation}
Since mixed Samuel multiplicities are nonnegative, applying Cauchy--Schwarz first to the local pairings and then to the sum over \(Z\) gives
\begin{equation}\label{eq:xij-bound}
\begin{aligned}
0\le x_{ij}
&=\sum_Z\langle D_{i,Z},D_{j,Z}\rangle_Z\le\sum_Z\|D_{i,Z}\|_Z\,\|D_{j,Z}\|_Z\\
&\le
\left(\sum_Z\|D_{i,Z}\|_Z^2\right)^{1/2}
\left(\sum_Z\|D_{j,Z}\|_Z^2\right)^{1/2}=\sqrt{x_i x_j}.
\end{aligned}
\end{equation}
Finally, the degree-$d$ generators of $I_i$ pull back to sections generating $\mathcal O_Y(H-F_i)$, since $I_i\mathcal O_Y=\mathcal O_Y(-F_i)$. Thus $H-F_i$ is globally generated and hence nef. Lemma~\ref{nefbeta} gives $0\le x_i\le1$, while the diagonal case of \eqref{pushforward} gives $x_i=x_{I_i}$. Summing \eqref{eq:xij-bound} over $i,j$, we obtain
\[
 Q=\sum_{i,j}x_{ij}\le\sum_{i,j}\sqrt{x_ix_j}
 =\bigl(\sum_i\sqrt{x_i}\bigr)^2.
\]
\end{proof}
\subsection{Separation and packing}
Write $x_S=x_{\aa_S}$.
\begin{proposition}\label{packing}
Assume that $n\ge4$ and that the defining forms are pairwise coprime. If
\[
 r(C)=r(T)=2,\quad |C|=j+2,\quad |T|=h+2,\quad
 1\le j\le h,\quad C\not\subset T,
\]
then
\begin{equation}\label{packineq}
 |C\cap T|\ge j,\qquad x_C+x_T\le1.
\end{equation}
\end{proposition}
\begin{proof}
By Lemma~\ref{cutoffincidence}, we have $|C\cap T|\ge j$. Moreover, the two Samuel cycles have no common codimension-two component. Otherwise, $r(C\cup T)\le2$, while $C\not\subset T$ gives $|C\cup T|\ge h+3$, contradicting $\operatorname{null}(C\cup T)\le h$.

If $C\cap T$ contains two distinct indices $p,q$, then pairwise coprimality implies that $(Q_p,Q_q)$ is a regular sequence. Thus $D_p\cdot D_q$ is an effective cycle of degree $d^2$. Since $(Q_p,Q_q)\subseteq\mathfrak a_C$ and $(Q_p,Q_q)\subseteq\mathfrak a_T$, monotonicity of Hilbert--Samuel multiplicity gives
\[
 D_p\cdot D_q\ge Z_{\mathfrak a_C},\qquad D_p\cdot D_q\ge Z_{\mathfrak a_T}.
\]
The two Samuel cycles have no common irreducible component, so
\[
 D_p\cdot D_q\ge Z_{\mathfrak a_C}+Z_{\mathfrak a_T}.
\]
Taking degrees and dividing by $d^2$ yields $x_C+x_T\le1$.

It remains to consider the case $C\cap T=\{p\}$. Then $j=1$ and $|C\cup T|=h+4$. Since $\operatorname{null}(C\cup T)\le h$, we have $\operatorname{codim}V_{C\cup T}\ge4$. Choose a general linear subspace $\Lambda\simeq\mathbb P^3\subset\mathbb P^n$ which avoids $V_{C\cup T}$ and intersects each codimension-two component of $V_C$ and $V_T$ properly. Put $B_C=V_C\cap\Lambda$ and $B_T=V_T\cap\Lambda$. These are disjoint closed subsets of dimension one.

Choose general linear combinations
\[
 g=\sum_{i\in C\setminus\{p\}}\alpha_iQ_i,\qquad
 r=\sum_{i\in T\setminus\{p\}}\beta_iQ_i.
\]
We may choose $g$ and $r$ so that the ideals $(Q_p,g)$ and $(Q_p,r)$ define complete-intersection curves on $\Lambda$, $r$ does not vanish identically on any curve component of $B_C$, $g$ does not vanish identically on any curve component of $B_T$, and $(Q_p,g,r)$ defines a zero-dimensional complete intersection on $\Lambda$.

Indeed, no curve component of $B_C$ is contained in the common zero locus of the equations indexed by $T\setminus\{p\}$; otherwise, it would be contained in $B_C\cap B_T=\varnothing$. The same holds with $C$ and $T$ interchanged. Since $B_C$ has dimension one, a general choice of $g$ also avoids every surface component of $V_\Lambda(Q_p)$. Thus $(Q_p,g)$ defines a complete-intersection curve, and we may require that $g$ does not vanish identically on any curve component of $B_T$. No curve component of $V_\Lambda(Q_p,g)$ can then be contained in the common zero locus of the equations indexed by $T\setminus\{p\}$; otherwise, it would be a curve component of $B_T$ on which $g$ vanishes identically. A general choice of $r$ therefore avoids all curve components of $V_\Lambda(Q_p,g)$ and $B_C$, as well as all surface components of $V_\Lambda(Q_p)$. Hence $(Q_p,r)$ defines a complete-intersection curve and $(Q_p,g,r)$ defines a zero-dimensional complete intersection on $\Lambda$.

Let $Z$ be a codimension-two component of $V_C$. At its generic point $\eta_Z$, the local ring $\OO_{\PP^n,\eta_Z}$ is a two-dimensional regular local ring. The inclusion $(Q_p,g)\OO_{\PP^n,\eta_Z}\subseteq\mathfrak a_C\OO_{\PP^n,\eta_Z}$ and monotonicity of Hilbert--Samuel multiplicity imply
\[
 e_{\OO_{\PP^n,\eta_Z}}((Q_p,g)\OO_{\PP^n,\eta_Z})
 \ge e_{\OO_{\PP^n,\eta_Z}}(\mathfrak a_C\OO_{\PP^n,\eta_Z}).
\]
Both ideals are primary to the maximal ideal of $\OO_{\PP^n,\eta_Z}$, since the corresponding zero loci have codimension two.

The coefficient of $Z$ in the cycle $D_p\cdot\operatorname{div}(g)$ is $e_{\OO_{\PP^n,\eta_Z}}((Q_p,g)\OO_{\PP^n,\eta_Z})$. Consequently, as effective cycles,
\[
 D_p\cdot\operatorname{div}(g)\ge Z_{\mathfrak a_C}.
\]
Similarly,
\[
 D_p\cdot\operatorname{div}(r)\ge Z_{\mathfrak a_T}.
\]

By compatibility of proper intersections with general linear sections, these coefficientwise inequalities restrict to
\[
 \operatorname{div}_\Lambda(Q_p)\cdot\operatorname{div}_\Lambda(g)\ge Z_{\mathfrak a_C}|_\Lambda,\qquad
 \operatorname{div}_\Lambda(Q_p)\cdot\operatorname{div}_\Lambda(r)\ge Z_{\mathfrak a_T}|_\Lambda.
\]
Moreover,
\[
 \deg(Z_{\mathfrak a_C}|_\Lambda)=\deg Z_{\mathfrak a_C},\qquad
 \deg(Z_{\mathfrak a_T}|_\Lambda)=\deg Z_{\mathfrak a_T}.
\]

Since $r$ contains no component of $Z_{\mathfrak a_C}|_\Lambda$, proper intersection with $\operatorname{div}_\Lambda(r)$ gives an effective zero-cycle $(Z_{\mathfrak a_C}|_\Lambda)\cdot\operatorname{div}_\Lambda(r)$ of degree $d\deg Z_{\mathfrak a_C}$. It is a subcycle of
\[
 \operatorname{div}_\Lambda(Q_p)\cdot\operatorname{div}_\Lambda(g)\cdot\operatorname{div}_\Lambda(r).
\]
Likewise, $(Z_{\mathfrak a_T}|_\Lambda)\cdot\operatorname{div}_\Lambda(g)$ is a subcycle of $\operatorname{div}_\Lambda(Q_p)\cdot\operatorname{div}_\Lambda(g)\cdot\operatorname{div}_\Lambda(r)$, of degree $d\deg Z_{\mathfrak a_T}$.

The two distinguished zero-cycles have disjoint supports, since the first is supported on $B_C$ and the second on $B_T$, while $B_C\cap B_T=V_{C\cup T}\cap\Lambda=\varnothing$. Both are therefore disjoint effective subcycles of
\[
 W=\operatorname{div}_\Lambda(Q_p)\cdot\operatorname{div}_\Lambda(g)\cdot\operatorname{div}_\Lambda(r).
\]
By Bezout's theorem, $\deg W=d^3$. It follows that
\[
 d\deg Z_{\mathfrak a_C}+d\deg Z_{\mathfrak a_T}\le d^3.
\]
Dividing by $d^3$ yields
\[
 x_C+x_T=\frac{\deg Z_{\mathfrak a_C}+\deg Z_{\mathfrak a_T}}{d^2}\le1,
\]
as required.
\end{proof}
\section{Concrete basis-dominated b-divisors}\label{concrete}
We choose a fixed effective divisor $G$ and a basis-dominated b-divisor $J$ in Lemma~\ref{interpolationn} to bound $E$.
This section makes explicit the basis-dominated $b$-divisors that will be used later.

\subsection{Scaled, rank, and parameter b-divisors}
First of all, by Lemma \ref{filtrationbase}, for an effective $\mathbb Q$-b-divisor $F$, the scaled divisor $bF$ is  basis-dominated if $0<b\le\beta_H(F)$.
This basis-dominated b-divisor will be used in the constructions that follow. Also, by Theorem \ref{rank}, we know that the normalized rank b-divisor $J_R:=\frac{R}{n+1}$ is  basis-dominated. Furthermore, 
let $P_1,\dots,P_{n+1}\in \CC[X_0,\dots,X_n]$ be $n+1$ degree-$d$ homogeneous polynomials with no common zero in $\PP^n$. Let $\mathfrak a_j, 1\leq j\leq n+1$ be homogeneous ideals with $P_j\in\mathfrak a_j$ for each $j$.
By Proposition \ref{parameter},  the b-divisor
$$J:= \frac{1}{(n+1)}\sum_{j=1}^{n+1}Y_{\mathfrak a_j}$$
is basis-dominated.  Such a ${\Bbb Q}$-b-divisor is called the {\it parameter b-divisor}.
\subsection{Weighted ideal-product b-divisors} 
Let \(I_1,\ldots,I_\ell\) be ideals generated by global sections of \(L\),
and take a common smooth birational model $
\pi:Y\longrightarrow\PP^n$
on which all the ideals \(I_i\) are principalized, and put $H=\pi^*L.$
Thus $
I_i\mathcal O_Y=\mathcal O_Y(-F_i).$
\begin{lemma}[Weighted ideal-product b-divisors]\label{lem:weighted-product}
Let \(I_1,\ldots,I_\ell\) be ideals generated by global sections of \(L\),
and let $
F_i=Y_{I_i}$
be their principalization b-divisors. Assume that each $V(I_i)$ has codimension at least two for every
\(i\). Let
$
p_i\ge0$ and $ \sum_{i=1}^{\ell}p_i=1$
be rational numbers, and put
\[
x_i=-\frac{H^{n-2}F_i^2}{H^n},
\qquad
x_{ij}=-\frac{H^{n-2}F_iF_j}{H^n}.
\]
Then
\begin{equation}\label{J}
J(\mathbf p;\mathbf F)
:=
\frac{3-\sum_{i,j}p_ip_jx_{ij}}{n+1}
\sum_{i=1}^{\ell}p_iF_i
\end{equation}
is basis-dominated with respect to \(L\).  
\end{lemma}
The $b$-divisor $J(\mathbf p;\mathbf F)$ is called the {\it weighted ideal-product  b-divisor} with weights $p_1, \dots,  p_{\ell}$.
\begin{proof} Denote by 
$
F_{\mathbf p}:=\sum_{i=1}^{\ell}p_iF_i.$
If $F_{\mathbf p}=0$, the claimed b-divisor is zero and the conclusion is immediate. We therefore assume $F_{\mathbf p}\ne0$.
We will apply the beta-constant estimate (Lemma \ref{nefbeta}) to \(F_{\mathbf p}\). We first verify that \(H-F_{\mathbf p}\) is nef. Indeed, by the argument in Proposition \ref{localintersection}, we have that \(H-F_i\) is nef. Since
$
\sum_{i=1}^{\ell}p_i=1,$
we have
\[
H-F_{\mathbf p}
=
H-\sum_i p_iF_i
=
\sum_i p_i(H-F_i).
\]
A nonnegative linear combination of nef divisors is nef. Therefore
$
H-F_{\mathbf p}$ is nef. Thus, noticing that  the image of
\(\operatorname{Supp}F_{\mathbf p}\) has codimension at least two,
Lemma~\ref{nefbeta} gives $0\leq x(F_{\mathbf p})\leq 1$ and 
\[
\beta_H(F_{\mathbf p})
\ge
\frac{3-x(F_{\mathbf p})}{n+1},
\]
where 
\begin{equation}\label{eq:x-weighted-product}
x(F_{\mathbf p})
=
-\frac{H^{n-2}F_{\mathbf p}^2}{H^n} =-\frac{H^{n-2}(\sum_{i,j}p_ip_jF_iF_j)}{H^n}  
=
\sum_{i,j}p_ip_j
\left(
-\frac{H^{n-2}F_iF_j}{H^n}
\right)=
\sum_{i,j}p_ip_jx_{ij}.
\end{equation}
Thus \[
\beta_H(F_{\mathbf p})
\ge
\frac{
3-\sum_{i,j}p_ip_jx_{ij}
}{n+1} >0.
\]
Lemma~\ref{filtrationbase} therefore implies that  $J(\mathbf p;\mathbf F)$ 
is basis-dominated.
\end{proof}
For a critical flag of length $\ell$, write $F_j=Y_{\aa_{S_j}}$ and $Q=\sum_{i,j}x_{ij}$. We use
\begin{equation}\label{eqterminal}
 J_{\mathrm{eq}}=\frac{3\ell^2-Q}{(n+1)\ell^3}\sum_{j=1}^\ell F_j,
 \qquad J_T=\frac{3-x_T}{n+1}F_h\quad(\ell=h,\ T=S_h).
\end{equation}
$ J_{\mathrm{eq}}$ is called the {\it equal-weight ideal-product $b$-divisor},  i.e. $p_i=1/\ell$. $J_T$ is obtained by taking $p_h=1$ and $p_i=0$ for $i<h$.

For the remainder of this section, assume $n\ge4$, $h\ge2$, and that the defining forms are pairwise coprime.

The use of  $J_{\mathrm{eq}}$ is in the following situation (see Section~\ref{coprime}):   the critical flag is \[
S_1\subsetneq S_2\subsetneq\cdots\subsetneq S_h=T,
\qquad
r(S_j)=2,
\qquad
|S_j|=j+2.
\]
 Let  $T_0\subset \{1, \dots, q\}$  be the set such that $r(T_0)=2$, $|T_0|=h+2$,  and with maximal Samuel degree
$x_0$. We assume that 
\begin{equation}\label{assumption}  S_1\subset T_0, \qquad
 |T\backslash T_0|=2.\end{equation}
Put
$
I_j=\mathfrak a_{S_j}=(Q_i:i\in S_j), 1\le j\le h.$
Thus
$
I_1\subset I_2\subset\cdots\subset I_h.$
Let
$F_j:=F_{I_j}$
be the principalization b-divisor associated with \(I_j\). Under the above assumption, we derive the upper bound for $Q$. Note that, since $r(T_0)=r(T)=2$, the  zero loci of
$\mathfrak a_{T_0}$ and $ \mathfrak a_T$ both have codimension at least two, the Samuel cycles $Z_{\mathfrak a_{T_0}}$ and $Z_{\mathfrak a_{T}}$ are defined in (\ref{samuelcycle}).

Choose two indices \(\alpha,\beta\in S_1\) such that
$
J_0=(Q_\alpha,Q_\beta)$
is a regular pair.  Since both equations have degree \(d\),
the complete intersection defined by \(J_0\) has degree \(d^2\).
Thus, after normalization by \(d^2\), the total degree of its
codimension-two cycle is 1.
Its codimension-two components are partitioned as
$$ \mathcal Z(J_0) = \mathcal Z_{T_0} \sqcup \mathcal Z_T \sqcup \mathcal Z_{\mathrm{rem}}, $$
where
\[
\mathcal Z_{T_0}=\{Z:Z\text{ occurs in }Z_{\mathfrak a_{T_0}}\},
\qquad
\mathcal Z_T=\{Z:Z\text{ occurs in }Z_{\mathfrak a_T}\}, \qquad \mathcal Z_{\mathrm{rem}}
:=\mathcal Z(J_0)\setminus
\bigl(\mathcal Z_{T_0}\cup\mathcal Z_T\bigr). \]
These two collections are disjoint. Indeed, a common component would imply \(r(T_0\cup T)\le2\). Since \(|T_0\cup T|=h+4\), this would give \(\text{null}(T_0\cup T)\ge h+2\), contradicting \(\text{null}\le h\). 
For each component, put $Q_Z=\|\sum_{j=1}^hD_{j,Z}\|_Z^2$, with the normalized pairing of Proposition~\ref{localintersection}. Hence
$$ Q = \sum_{Z\in\mathcal Z_{T_0}}Q_Z + \sum_{Z\in\mathcal Z_T}Q_Z + \sum_{Z\in\mathcal Z_{\mathrm{rem}}}Q_Z. $$

On a common principalization of \(J_0,I_1,\ldots,I_h\), let \(D_{0,Z}\) denote the exceptional divisor associated with \(J_0\) (see (\ref{local})).
For simplicity, we write
\[
\gamma_{0,Z}: =\|D_{0,Z}\|_Z^2, \qquad
\gamma_{1,Z}:=\|D_{h-1,Z}\|_Z^2, \qquad
\gamma_{2,Z}:= \|D_{h,Z}\|_Z^2,  \qquad
\gamma_j:=\sum_{Z\in\mathcal Z_T}\gamma_{j,Z}, j=0,1,2.
\]
Note that $\gamma_0, \gamma_1, \gamma_2$ are the normalized Samuel masses of $J_0, I_{h-1}$ and $I_h$ restricted to the $T$-components. In particular, $\gamma_2=x_T$. 
The inclusions $
J_0\subset I_{h-1}\subset I_h$ and the property that Samuel multiplicity is reverse monotone with respect to inclusion,
imply
$
0\le \gamma_{2, Z} \le \gamma_{1, Z}\le \gamma_{0, Z},$ and hence $0\le \gamma_{2} \le \gamma_{1}\le \gamma_{0}.$

Let $\delta:= \sum_{Z\in\mathcal Z_{T_0}} \gamma_{0, Z}$, i.e. $\delta$ is the normalized Samuel mass of $J_0$ restricted to the $T_0$-components. Thus $\delta+\gamma_0+\mbox{remaining mass}=1$,
which gives $\gamma_0\le 1-\delta.$
On a component belonging to the Samuel cycle of \(T_0\),
the Samuel multiplicity of \(J_0\) dominates that of
\(\mathfrak a_{T_0}\).  Consequently
$\delta\ge x_0.$
Since \(T\neq T_0\) and both have rank two and cardinality \(h+2\),
Proposition~\ref{packing} gives
$
x_T+x_0\le 1.$
By the maximal choice of \(T_0\), we get
$
x_T\le x_0.$ Therefore $x_T\le \frac12.$
To summarize, we have
$$\delta\ge x_0\ge \gamma_2, \qquad 0 \leq \gamma_2 \leq \gamma_1\leq \gamma_0\leq 1-\delta, \qquad \gamma_2=x_T\leq \frac12.$$
Since $|T\setminus T_0|=2$, let the two indices in $T\setminus T_0$ enter the flag at levels
$
e_1<e_2.$
\begin{lemma}\label{lem:Qmaster} With the notation above, under assumption~\eqref{assumption}, we have
\[
\begin{aligned}
Q\le{}&
(e_1-1)^2\delta
+(h-1)^2(1-\delta-\gamma_0)
+(h-2)^2\gamma_0\\
&+\gamma_1+3\gamma_2
+2(h-2)\sqrt{\gamma_0\gamma_1}\\
&+2(h-2)\min\left\{
\sqrt{\gamma_0\gamma_2},
\,
\gamma_2+\sqrt{\gamma_2(\gamma_0-\gamma_1)}
\right\},
\end{aligned}
\]
\end{lemma}
\begin{proof} 

\medskip
\noindent
\textbf{The \(T_0\)-components.}
Fix \(Z\in\mathcal Z_{T_0}\). We first observe that
\(Q_\alpha\) is a unit at \(\eta_Z\) for every
\(\alpha\notin T_0\). Otherwise, all equations indexed by
\(T_0\cup\{\alpha\}\) would vanish along \(Z\), so
$
r(T_0\cup\{\alpha\})\le2.$
Since \(|T_0|=h+2\), this would imply
$
\text{null}(T_0\cup\{\alpha\})
=|T_0\cup\{\alpha\}|-r(T_0\cup\{\alpha\})
\ge h+1,$
contrary to \(\text{null}\le h\).

The first index outside \(T_0\) enters the flag at level \(e_1\).
Thus, for $j\ge e_1$, 
$
(I_j)_{\eta_Z}=\mathcal O_{\mathbb P^n,\eta_Z}$ and $D_{j,Z}=0$.
For \(1\le j<e_1\), the inclusion \(J_0\subseteq I_j\) gives
$
\|D_{j,Z}\|_Z^2\le\|D_{0,Z}\|_Z^2=\gamma_{0,Z}.$
By the triangle inequality,
\[
Q_Z
=\|\sum_{j=1}^{e_1-1}D_{j,Z}\|_Z^2
\le
\left(\sum_{j=1}^{e_1-1}\|D_{j,Z}\|_Z\right)^2
\le(e_1-1)^2\gamma_{0,Z}.
\]
Summing over \(Z\in\mathcal Z_{T_0}\), we obtain
$
\sum_{Z\in\mathcal Z_{T_0}}Q_Z
\le(e_1-1)^2\delta.$

\noindent
\textbf{The \(T\)-components.}
 We prove that 
 \begin{equation}\label{T} \sum_{Z\in\mathcal Z_T} Q_Z\le \Phi(\gamma_0, \gamma_1, \gamma_2),
\end{equation} where 
\begin{equation}\label{Phi}
\begin{aligned}
\Phi(\gamma_0,\gamma_1,\gamma_2)
={}&(h-2)^2\gamma_0+\gamma_1+3\gamma_2+2(h-2)\sqrt{\gamma_0\gamma_1}\\
&+2(h-2)\min\!\left\{
\sqrt{\gamma_0\gamma_2},
\ \gamma_2+\sqrt{\gamma_2(\gamma_0-\gamma_1)}
\right\}.
\end{aligned}
\end{equation}

Fix \(Z\in\mathcal Z_T\). For the local calculation, write
\(D_j=D_{j,Z}\), including \(j=0\), and suppress the subscript
\(Z\) on the normalized pairing and norm.

Since the flag grows by one index at each step, locally
\(I_h=I_{h-1}+(Q_{\mathrm{new}})\).
After trivializing \(\OO_{\PP^n}(d)\) over the local base, we regard
\(Q_{\mathrm{new}}\) as a regular function. On the common local
principalization, removing the common invertible factor
\(\OO_{Y_Z}(-D_h)\) from this ideal equality gives
\[
\OO_{Y_Z}\bigl(-(D_{h-1}-D_h)\bigr)
+
\OO_{Y_Z}\bigl(-(\operatorname{div}(Q_{\mathrm{new}})-D_h)\bigr)
=\OO_{Y_Z}.
\]
Both divisors \(D_{h-1}-D_h\) and
\(\operatorname{div}(Q_{\mathrm{new}})-D_h\) are effective, so this
equality shows that their supports are disjoint. Moreover,
\(D_{h-1}-D_h\) is supported on complete exceptional curves, and
therefore its intersection with the principal divisor
\(\operatorname{div}(Q_{\mathrm{new}})\) is zero. Consequently,
\[
\begin{aligned}
(D_{h-1}-D_h)\cdot D_h
=(D_{h-1}-D_h)\cdot\operatorname{div}(Q_{\mathrm{new}})
-(D_{h-1}-D_h)\cdot
\bigl(\operatorname{div}(Q_{\mathrm{new}})-D_h\bigr)
=0.
\end{aligned}
\]
Hence
\begin{equation}\label{eq:mixed-last-two}
\langle D_{h-1},D_h\rangle
=\|D_h\|^2=\gamma_{2,Z}.
\end{equation}

For \(1\le j\le h-2\), the inclusions \(J_0\subseteq I_j\subseteq I_{h-1}\) give \(D_0\ge D_j\ge D_{h-1}\). Since \(D_0\) and \(D_j\) are \(\pi_Z\)-anti-nef and \(D_0-D_j\) is effective,
$
\gamma_{0,Z}-\|D_j\|^2
=\langle D_0+D_j,D_0-D_j\rangle
\ge0.$

Write \(D_j=D_{h-1}+P_j\), where \(P_j\ge0\). Since \(D_{h-1}\) is also \(\pi_Z\)-anti-nef, we have \(\langle D_{h-1},P_j\rangle\ge0\). Thus
\[
\begin{aligned}
\|P_j\|^2
&=\|D_j\|^2-\|D_{h-1}\|^2
  -2\langle D_{h-1},P_j\rangle \le\gamma_{0,Z}-\gamma_{1,Z}.
\end{aligned}
\]
By Cauchy--Schwarz,
$
\langle D_j,D_h\rangle
\le\sqrt{\gamma_{0,Z}\gamma_{2,Z}}.$
On the other hand, \eqref{eq:mixed-last-two} gives
\[
\begin{aligned}
\langle D_j,D_h\rangle
&=\gamma_{2,Z}+\langle P_j,D_h\rangle \le\gamma_{2,Z}
+\sqrt{\gamma_{2,Z}
       (\gamma_{0,Z}-\gamma_{1,Z})}.
\end{aligned}
\]
Consequently,
\begin{equation}\label{eq:mixed-min-bound}
\langle D_j,D_h\rangle
\le
\min\left\{
\sqrt{\gamma_{0,Z}\gamma_{2,Z}},
\,
\gamma_{2,Z}
+\sqrt{\gamma_{2,Z}
       (\gamma_{0,Z}-\gamma_{1,Z})}
\right\}.
\end{equation}

The triangle inequality and Cauchy--Schwarz also give
\[
\|\sum_{j=1}^{h-2}D_j\|^2
\le(h-2)^2\gamma_{0,Z},
\qquad
\sum_{j=1}^{h-2}\langle D_j,D_{h-1}\rangle
\le(h-2)\sqrt{\gamma_{0,Z}\gamma_{1,Z}}.
\]
Applying the preceding estimates, we obtain (note we write $D_j:=D_{j, Z}$)
\[
\begin{aligned}
Q_Z
&=\|\sum_{j=1}^{h}D_j\|^2 =\|\sum_{j=1}^{h-2}D_j+D_{h-1}+D_h\|^2
=\|\sum_{j=1}^{h-2}D_j\|^2+\|D_{h-1}\|^2+\|D_h\|^2\\
&\quad+2\langle \sum_{j=1}^{h-2}D_j ,D_{h-1} \rangle
+2\langle \sum_{j=1}^{h-2}D_j, D_h \rangle
+2\langle D_{h-1},D_h \rangle\\
&=
\|\sum_{j=1}^{h-2}D_j\|^2
+\gamma_{1,Z}+3\gamma_{2,Z}
+2\sum_{j=1}^{h-2}\langle D_j,D_{h-1}\rangle
+2\sum_{j=1}^{h-2}\langle D_j,D_h\rangle\\
&\le(h-2)^2\gamma_{0,Z}
+\gamma_{1,Z}+3\gamma_{2,Z}
+2(h-2)\sqrt{\gamma_{0,Z}\gamma_{1,Z}}\\
&\qquad
+2(h-2)\min\left\{
\sqrt{\gamma_{0,Z}\gamma_{2,Z}},
\,
\gamma_{2,Z}
+\sqrt{\gamma_{2,Z}
       (\gamma_{0,Z}-\gamma_{1,Z})}
\right\}.
\end{aligned}
\]

We now sum over \(Z\in\mathcal Z_T\). By Cauchy--Schwarz
and the definitions of \(\gamma_0,\gamma_1,\gamma_2\),
\[
\begin{aligned}
\sum_{Z\in\mathcal Z_T}
\sqrt{\gamma_{0,Z}\gamma_{1,Z}}
&\le\sqrt{\gamma_0\gamma_1},~
\sum_{Z\in\mathcal Z_T}
\sqrt{\gamma_{0,Z}\gamma_{2,Z}}
&\le\sqrt{\gamma_0\gamma_2},~
\sum_{Z\in\mathcal Z_T}
\sqrt{\gamma_{2,Z}(\gamma_{0,Z}-\gamma_{1,Z})}
&\le\sqrt{\gamma_2(\gamma_0-\gamma_1)}.
\end{aligned}
\]
Then
\[
\begin{aligned}
\sum_{Z\in\mathcal Z_T}Q_Z
\le{}&(h-2)^2\gamma_0+\gamma_1+3\gamma_2
+2(h-2)\sqrt{\gamma_0\gamma_1}+2(h-2)\min\left\{
\sqrt{\gamma_0\gamma_2},
\,
\gamma_2+\sqrt{\gamma_2(\gamma_0-\gamma_1)}
\right\}.
\end{aligned}
\]
\medskip
\noindent
\textbf{The remaining components.}
Fix \(Z\in\mathcal Z_{\mathrm{rem}}\). Since \(Z\) does not
belong to the Samuel cycle of \(I_h=\mathfrak a_T\), the
localized ideal \((I_h)_{\eta_Z}\) is the unit ideal.
Thus \(D_{h,Z}=0\). Moreover, \(J_0\subseteq I_j\) gives
\[
\|D_{j,Z}\|_Z^2\le\gamma_{0,Z},
\qquad 1\le j\le h-1.
\]
By the triangle inequality,
\[
Q_Z
=\|\sum_{j=1}^{h-1}D_{j,Z}\|_Z^2
\le
\left(\sum_{j=1}^{h-1}\|D_{j,Z}\|_Z\right)^2
\le(h-1)^2\gamma_{0,Z}.
\]
Since the total normalized Samuel mass of \(J_0\) is \(1\),
$
\sum_{Z\in\mathcal Z_{\mathrm{rem}}}\gamma_{0,Z}
=1-\delta-\gamma_0.$
Consequently,
\[
\sum_{Z\in\mathcal Z_{\mathrm{rem}}}Q_Z
\le(h-1)^2(1-\delta-\gamma_0).
\]

Combining the above estimates for the  three classes of components, we derive the estimate for $Q$, which proves the lemma.
\end{proof}
The above lemma gives an important consequence about the upper bound of $Q$.
\begin{corollary}\label{upperQn}  Under the assumption of (\ref{assumption}), then 

 (i) 
$$
Q
\le (h-1)^2 -
\bigl((h-1)^2-(e_1-1)^2-C_h\bigr)\gamma_2, $$
where $C_h
=
3h-4+\frac{1}{h-1}.$

 (ii) Assume that $\gamma_0>0$. For \(h\ge6\), put $z:=\gamma_2/\gamma_0$ and $y:=\gamma_1/\gamma_0$.  Then we have the following estimates: If \(0\le z\le1/3\), then \(\gamma_2\le1/4\) and
\[
Q\le(h-1)^2+\left(h-1+\frac1{h-1}\right)\gamma_2.
\]
If \(1/3\le z\le9/16\), then \(\gamma_2\le9/25\) and
\[
Q\le(h-1)^2+\frac{7(h-2)}{30}+1.
\]
Finally, if \(9/16\le z\le1\), then \(\gamma_2\le1/2\) and
\[
Q\le(h-1)^2+\frac{h+3}{5}.
\] \end{corollary}
\begin{proof}  We first prove (i). If $\gamma_0=0$, then $\gamma_1=\gamma_2=0$, and Lemma~\ref{lem:Qmaster} gives
\[
 Q\le(e_1-1)^2\delta+(h-1)^2(1-\delta)\le(h-1)^2,
\]
which proves (i) in this case.

Assume now that $\gamma_0>0$, and put $z=\gamma_2/\gamma_0$ and $y=\gamma_1/\gamma_0$. By \eqref{Phi},
\[
 \Phi(\gamma_0,\gamma_1,\gamma_2)-(h-1)^2\gamma_0
 =\gamma_0D(z,y),
\]
where
\[
 D(z,y)=y-1+2(h-2)(\sqrt y-1)
 +2(h-2)\min\{\sqrt z,z+\sqrt{z(1-y)}\}+3z.
\]
Using $\sqrt y-1\le-(1-y)/2$, we obtain
\[
 D(z,y)\le-(h-1)(1-y)+(2h-1)z+2(h-2)\sqrt{z(1-y)}.
\]
Completing the square gives
\[
 \begin{aligned}
 D(z,y)
 &\le-(h-1)\left(\sqrt{1-y}-\frac{h-2}{h-1}\sqrt z\right)^2
 +\left(2h-1+\frac{(h-2)^2}{h-1}\right)z\\
 &\le C_hz,
 \qquad C_h=3h-4+\frac1{h-1}.
 \end{aligned}
\]
Since $\gamma_0z=\gamma_2$, Lemma~\ref{lem:Qmaster} therefore gives
\[
 Q\le(h-1)^2-\bigl((h-1)^2-(e_1-1)^2\bigr)\delta+C_h\gamma_2.
\]
Using $\delta\ge\gamma_2$ and $e_1\le h-1$, we conclude that
\[
 Q\le(h-1)^2-\bigl((h-1)^2-(e_1-1)^2-C_h\bigr)\gamma_2,
\]
which proves (i).

To prove (ii), assume $h\ge6$ and $\gamma_0>0$. Recall that
\[
 0\le\gamma_2\le\gamma_1\le\gamma_0\le1-\delta,
 \qquad \delta\ge\gamma_2,
 \qquad \gamma_2\le\frac12.
\]
Since $e_1\le h-1$, Lemma~\ref{lem:Qmaster} gives
\[
 Q\le(h-1)^2-(2h-3)\delta+\gamma_0D(z,y).
\]
Using $\delta\ge\gamma_2=z\gamma_0$, we obtain
\[
 Q\le(h-1)^2+\gamma_0\bigl(D(z,y)-(2h-3)z\bigr).
\]
Moreover, $\gamma_0+\gamma_2\le1$, so
\[
 \gamma_0\le\frac1{1+z},
 \qquad \gamma_2\le\frac z{1+z}.
\]
Consequently,
\[
 Q\le(h-1)^2+
 \max\{\frac{D(z,y)-(2h-3)z}{1+z},0\}.
 \tag{A}
\]
The bounds $\gamma_2\le1/4$, $\gamma_2\le9/25$, and $\gamma_2\le1/2$ in the three respective ranges follow from $\gamma_2\le z/(1+z)$.

For $0\le z\le1/3$, the estimate $D(z,y)\le C_hz$ proved in (i) gives
\[
 \begin{aligned}
 Q
 &\le(h-1)^2+\bigl(C_h-(2h-3)\bigr)\gamma_2\\
 &=(h-1)^2+\left(h-1+\frac1{h-1}\right)\gamma_2.
 \end{aligned}
 \tag{C}
\]

To establish the remaining estimates, assume $1/3\le z<1$. The two expressions in the minimum defining $D(z,y)$ are equal when
\[
 \sqrt z=z+\sqrt{z(1-y)},
\]
or equivalently, at $y_0=2\sqrt z-z$, which satisfies $z\le y_0\le1$. For $y\le y_0$, the minimum equals $\sqrt z$, and $D(z,y)$ increases with $y$. For $y>y_0$, its derivative is
\[
 \frac{\partial D}{\partial y}
 =1+\frac{h-2}{\sqrt y}
 -\frac{(h-2)\sqrt z}{\sqrt{1-y}},
\]
which decreases with $y$. Its right-hand limit at $y=y_0$ is
\[
 1-(h-2)\left(
 \frac{\sqrt z}{1-\sqrt z}
 -\frac1{\sqrt{2\sqrt z-z}}
 \right).
\]
The expression in parentheses increases with $z$. At $z=1/3$, it is greater than $1/4$, since
\[
 \frac1{\sqrt{2/\sqrt3-1/3}}
 <\frac{2\sqrt3+1}{4},
\]
which, after squaring and simplifying, is equivalent to $37<22\sqrt3$. Since $h-2\ge4$, the right derivative at $y_0$ is negative. Thus $D(z,y)$ is maximized at $y_0$. If $z=1$, then $z\le y\le1$ forces $y=1=y_0$, so the same conclusion holds.

Substituting $y=y_0$ gives
\[
 D(z,y)-(2h-3)z\le E_h(z),
\]
where
\[
 E_h(z)
 =2(h-2)\sqrt{2\sqrt z-z}
 -(2h-3)+(2h-2)\sqrt z+(5-2h)z.
 \tag{D}
\]
We use the elementary bounds
\[
 \sqrt{2\sqrt z-z}\le\frac23+\frac5{12}\sqrt z,
 \qquad
 \sqrt{2\sqrt z-z}\le\frac45+\frac9{40}\sqrt z.
 \tag{E}
\]
Indeed, both right-hand sides are positive, and their squares minus $2\sqrt z-z$ are, respectively,
\[
 \frac{(13\sqrt z-8)^2}{144},
 \qquad
 \frac{(41\sqrt z-32)^2}{1600}.
\]

Using the first bound in (E), we obtain
\[
 \left(\frac{7(h-2)}{30}+1\right)(1+z)-E_h(z)
 \ge\frac{h-2}{30}(67z-85\sqrt z+27)+2(1-\sqrt z)>0.
\]
Here $67z-85\sqrt z+27$ is a quadratic in $\sqrt z$ with discriminant $-11$ and positive leading coefficient, and $\sqrt z\le1$. Hence
\[
 E_h(z)\le\left(\frac{7(h-2)}{30}+1\right)(1+z).
\]
Since this upper bound is positive, (A) yields
\[
 Q\le(h-1)^2+\frac{7(h-2)}{30}+1.
\]
In particular, this proves the estimate for $1/3\le z\le9/16$.

Finally, if $z\ge9/16$, then $\sqrt z\ge3/4$. Using the second bound in (E), we obtain
\[
 \frac{h+3}{5}(1+z)-E_h(z)
 \ge\frac{h-2}{20}(44z-49\sqrt z+12)+2(1-\sqrt z)\ge0,
\]
because
\[
 44z-49\sqrt z+12
 =44\left(\sqrt z-\frac34\right)\left(\sqrt z-\frac4{11}\right).
\]
Applying (A) again gives
\[
 Q\le(h-1)^2+\frac{h+3}{5}.
\]
This completes the proof of (ii).

\end{proof}

We also derive the upper bound of $Q$ in the  case that 
\begin{equation}\label{assumption-notcontained}  S_1\not\subset T_0.\end{equation}
 From (\ref{CS}),
$$ \sum_{i, j=1}^h x_{ij} \leq \sum_{i, j=1}^h \sqrt{x_i x_j}= \left(\sum_{j=1}^h \sqrt{x_j}\right)^2.$$
For each $j$, since $S_1\subset S_j$, we have $S_j\not\subset T_0$. Proposition \ref{packing} gives
$
 x_j+x_0\le1,$
while maximality of $x_0$ gives $
 x_h\le x_0.$ 
 Thus, $x_h$ satisfies both $x_h\leq x_0$ and $x_h\leq 1-x_0$. Thus
 $$\sqrt{x_h}\leq  \min\{\sqrt{x_0},\sqrt{1-x_0}\}.$$
 For other terms, $$\sqrt{x_j}\leq \sqrt{1-x_0}, ~~~j=1, \dots, h-1.$$ Hence, we get, under assumption~\eqref{assumption-notcontained}, 
\begin{equation}\label{Qe} Q:=\sum_{i, j=1}^h x_{ij}  \leq \left(\sum_{j=1}^h \sqrt{x_j}\right)^2
 \le
 \left(
 (h-1)\sqrt{1-x_0}
 +
 \min\{\sqrt{x_0},\sqrt{1-x_0}\}
 \right)^2
 \le
 \frac{h^3}{h+2},
\end{equation}
For the last inequality, if $x_0\le1/2$, Cauchy--Schwarz gives
\[
 \bigl((h-1)\sqrt{1-x_0}+\sqrt{x_0}\bigr)^2
 \le(h-1)^2+1
 \le\frac{h^3}{h+2},
\]
If $x_0\ge1/2$, then
\[
 \bigl((h-1)\sqrt{1-x_0}+\sqrt{1-x_0}\bigr)^2
 =h^2(1-x_0)\le\frac{h^2}{2}\le\frac{h^3}{h+2}.
\]
\subsection{Two-ideal weighted product b-divisor \texorpdfstring{$J_{1h}$}{J1h}}
Again, consider the critical flag  \[
S_1\subsetneq S_2\subsetneq\cdots\subsetneq S_h=T,
\qquad
r(S_j)=2,
\qquad
|S_j|=j+2.
\]
Put
$
I_j=\mathfrak a_{S_j}=(Q_i:i\in S_j), 1\le j\le h.$  Define
\[
 J_{1h}=b(pF_1+qF_h),
\]
where
\[
 p=\frac{h-1}{h},\qquad q=\frac1h,\qquad
 b=\frac{3-(p^2x_1+2pqx_{1h}+q^2x_h)}{n+1}.
\]
By Lemma~\ref{lem:weighted-product}, $J_{1h}$ is basis-dominated. Again, let  $T_0\subset \{1, \dots, q\}$  be the set such that $r(T_0)=2$, $|T_0|=h+2$,  and with maximal Samuel degree
$x_0$. We will use it in Section~\ref{coprime} under the assumption
\begin{equation}\label{assumption-oneoutside}
 S_1\subset T_0,\qquad |T\setminus T_0|=1,\qquad I_1=\mathfrak a_{S_1},\quad I_h=\mathfrak a_T.
\end{equation}
Let $ J_0=(Q_\alpha,Q_\beta)$, $ \alpha,\beta\in S_1$, be as above. 
Because \(J_0\) is the complete intersection of two degree-\(d\) hypersurfaces, its normalized codimension-two cycle has total mass \(1\). Since
$ J_0\subset I_1$,  $ x_1\le 1. $
 Since \(T\neq T_0\) and both \(T,T_0\) are rank-two sets of cardinality \(h+2\), Proposition~\ref{packing} gives
$ x_T+x_0\le1. $ Thus $ x_T\le1-x_0. $
But $x_0$ is maximum,  so $x_T\le x_0.$  Since $x_h=x_T$, 
$x_h\le\min\{x_0,1-x_0\}\le\frac12. $
We now estimate $x_{1h}:=-\frac{H^{n-2}F_1F_h}{H^n}$, 
where  \(F_1,F_h\) are the  principalization divisors of $I_1, I_h$. The quantity \(x_{1h}\) is the normalized mixed Samuel/intersection number of \(I_1\) and \(I_h\).
As above, let  \(D_{1,Z}\) and \(D_{h,Z}\) be  the local exceptional divisors over a codimension-two component \(Z\), corresponding to  \(I_1\) and \(I_h\) (see Proposition~\ref{localintersection}). Then
$$ x_{1h,Z} = \langle D_{1,Z},D_{h,Z}\rangle_Z, \qquad x_{1h}=\sum_Z x_{1h,Z}. $$
 As above,   \(T_0\)-components of $J_0$  carry mass
$ \delta \ge x_0$,  so the total \(J_0\)-mass outside the \(T_0\)-components is at most
$ 1-\delta \le 1-x_0. $
Now the key point is that \(F_h\) contributes nothing on the \(T_0\)-components. Indeed, since \(T\) contains an index outside \(T_0\), that outside equation is a unit at the generic point of every \(T_0\)-component. Hence
$ (I_h)_{\eta_Z}=\mathcal O_{\mathbb P^n,\eta_Z}$ for $ Z\in\mathcal Z_{T_0}$, 
and so $ D_{h,Z}=0$ for  $Z\in\mathcal Z_{T_0}.$
Therefore only the complementary, in particular \(T\)-components, can contribute to \(x_{1h}\).
For such a component \(Z\), because $ J_0\subset I_1$, monotonicity gives
$ \|D_{1,Z}\|_Z^2 \le \|D_{0,Z}\|_Z^2 =\gamma_{0, Z}. $
Consequently,
$$ \sum_{Z\in\mathcal Z_T}\|D_{1,Z}\|_Z^2 \le \sum_{Z\in\mathcal Z_T}\gamma_{0, Z} =\gamma_0  \le 1-\delta  \le 1-x_0. $$
On the other hand,
$ \sum_{Z\in\mathcal Z_T}\|D_{h,Z}\|_Z^2=x_h. $
By Cauchy--Schwarz, we have
$$ \begin{aligned} x_{1h} &= \sum_{Z\in\mathcal Z_T} \langle D_{1,Z},D_{h,Z}\rangle_Z\le \left( \sum_{Z\in\mathcal Z_T}\|D_{1,Z}\|_Z^2 \right)^{1/2} \left( \sum_{Z\in\mathcal Z_T}\|D_{h,Z}\|_Z^2 \right)^{1/2}\le \sqrt{(1-x_0)x_h}. \end{aligned} $$
Note that  $\sqrt{(1-x_0)x_h}\leq  \sqrt{(1-x_0)x_0}\leq {1/2}$ since $0\leq x_0\leq 1$.
Therefore, 
$p^2x_1+2pq x_{1h}+q^2x_h \leq p^2 +pq +\frac{q^2}{2}.$
Hence
\begin{equation}\label{ihI} v(J_{1h})
 \ge
  \frac{3-(p^2+pq+q^2/2)}{n+1}(p v(F_1)+q v(F_h)).
\end{equation}
\section{The coprime excess estimate for \texorpdfstring{$h\ge2$}{h at least 2}}\label{coprime}
In this section, we prove Theorem \ref{excessmain}, assuming that  $h\ge 2$ and   $Q_1, \dots, Q_q$ are pairwise coprime.
We also assume $n\ge4$,  $q>N$. Let $L={\mathcal O}_{\PP^n({\CC})}(d)$. Set
\begin{equation}\label{ca}
 c=\frac{(n+2)h}{3},\qquad a=\frac{n+1}{n+2}.
\end{equation}
To prove Theorem \ref{excessmain}, we construct one fixed $G\sim_{\mathbb Q}(1-a)L$ and a finite join $J$ of basis-dominated b-divisors satisfying 
${E\over c}\leq G+aJ$, and then apply Lemma \ref{interpolationn}.  
By the critical-flag identity (Proposition  \ref{flags}), it is enough to check, for each critical flag  $\mathfrak f=(S_1,\ldots,S_\ell)$ and every divisorial valuation $v$, 
\begin{equation}\label{key}(n+2)\bigl(v(G)+a\,v(J)\bigr)\ge\frac3h\sum_{j=1}^{\ell}v(\mathfrak a_{S_j}) = {3(u_1+\cdots + u_{\ell})\over h},\end{equation}
where 
$u_j:=v(\aa_{S_j})=\min_{i\in S_j}v(D_i)$.
 A rank-one set is a singleton and has nullity zero. Since the first member of a critical flag has nullity one, every critical flag begins at rank at least two. Let $s$ be the largest size of the rank-two index sets.   Because $\text{null}(S)\le h$  from Lemma \ref{nullity}, and 
$|S|=r(S)+\text{null}(S)=2+\text{null}(S)$, we always have that  $s\le h+2$.
The argument below first separates the cases $s\le h+1$ and $s=h+2$; only in the latter case do we further separate full rank-two flags from the other flags.

\subsection{No rank-two set of size \texorpdfstring{$h+2$}{h+2}}
Recall that  $s$ is the largest size of a rank-two set. Choose $T_0$ of size $s$, and suppose $s\le h+1$. Put
\[
 G=\frac1{(n+2)s}\sum_{i\in T_0}D_i,\qquad J=J_R.
\]
Lemma \ref{threshold} reduces the desired inequality to, for any active set $S$,
\begin{equation}\label{noranktwo}
 \frac{|S\cap T_0|}{s}+r(S)\ge\frac{3\text{null}(S)}h.
\end{equation}
Rank one has nullity zero; ranks at least three follow from $\text{null}(S)\le h$. At rank two let $t:=|S|\le s$.    In this case, by using $t=|S|=r(S)+\text{null}(S)=2+\text{null}(S)$, we get $\text{null}(S)=t-2$. 
Hence, we only need to check that $ \frac{|S\cap T_0|}{s}+2 \ge\frac{3(t-2)}h.$
Lemma \ref{cutoffincidence}
gives $
 |S\cap T_0|\ge\max\{s+t-h-4, 0\}.$
 
 If $s<(h+4)/2$, then $t\le s\le(2h+6)/3$, so $2 \ge\frac{3(t-2)}h$ holds. Otherwise, for \(t\le h+4-s\), we again have
$
t\le h+4-s\le\frac{h+4}{2}\le\frac{2h+6}{3}$, hence $ 2\ge\frac{3(t-2)}h$ again holds.
The remaining interval is $ h+4-s\le t\le s$.  Here  $|S\cap T_0|\ge s+t-h-4$, so
\[
F_s(t):=\frac{s+t-h-4}{s}+2-\frac{3(t-2)}h
\]
is affine in \(t\). Therefore, checking its two endpoints is enough.  It is nonnegative at the left endpoint.
At the right endpoint \(t=s\), $$
hsF_s(s)
=h(2s-h-4)+2hs-3s(s-2)\\
=-3s^2+(4h+6)s-h^2-4h.$$ Write
$
P(s):=-3s^2+(4h+6)s-h^2-4h.$
The case under consideration has $
\frac{h+4}{2}\le s\le h+1.$
Since \(P''(s)=-6<0\), \(P\) is concave and lies above the line joining its endpoint values. Those values are
\[
P\!\left(\frac{h+4}{2}\right)=\frac{h(h+4)}4>0,
\qquad
P(h+1)=3>0.
\]
Consequently \(P(s)>0\) throughout the interval. This proves \(F_s(s)\ge0\).
This proves \eqref{noranktwo}.

\subsection{Flags which are not full rank-two flags}
Now suppose some rank-two set has size $h+2$. Choose such a set $T_0$ with maximal mass $x_0$,  and fix
\begin{equation}\label{fixedG}
 G=\frac1{(n+2)(h+2)}\sum_{i\in T_0}D_i.
\end{equation}
For a critical flag put $u_j=v(\aa_{S_j})=\min_{i\in S_j}v(D_i)$, so $u_1\ge\cdots\ge u_\ell\ge0$. Let $r$ be the number of rank-two sets in the flag.
During the rank-two portion, $|S_j|=\operatorname{null}(S_j)+r(S_j)=j+2$, so Lemma \ref{cutoffincidence}, noticing that $|T_0|=h+2$,  gives
$|S_j\cap T_0|\ge j$ for $j=1, \dots, r$.
But every \(i\in S_j\) satisfies
$ v(D_i)\ge u_j $ because $ u_j=\min_{i\in S_j}v(D_i). $
Hence \(S_j\cap T_0\) contains at least \(j\) indices of \(T_0\) whose valuations are at least \(u_j\) for $j=1, \dots, r$.
Therefore
\begin{equation}\label{incidencevalues}
 \sum_{i\in T_0}v(D_i)\ge\sum_{j=1}^ru_j.
\end{equation}
Since $\operatorname{ht}\aa_{S_1}\ge2$ and, if $r<\ell$, $\operatorname{ht}\aa_{S_{r+1}}\ge3$, the same argument as in the proof of Theorem~\ref{rank} allows us to choose two degree-$d$ forms in $\aa_{S_1}$ forming a regular sequence and, if $r<\ell$, a third in $\aa_{S_{r+1}}$ extending it. Complete these forms to a regular sequence $P_1,\ldots,P_{n+1}$ of degree $d$, and put
\[
 J_{\mathrm{par}}=\frac1{n+1}\sum_{k=1}^{n+1}Y_{(P_k)}.
\]
By Proposition~\ref{parameter}, $J_{\mathrm{par}}$ is basis-dominated. Set $u_{\ell+1}=0$. Since $(n+2)a=n+1$, we have
\[
 (n+2)a\,v(J_{\mathrm{par}})\ge 2u_1+\mathbf1_{\{r<\ell\}}u_{r+1}.
\]
Together with \eqref{incidencevalues}, this gives 
\begin{equation}\label{eq:29-expandedn}
(n+2)( v(G)+a v(J_{\mathrm{par}}))
 \ge
 \frac{1}{(h+2)}\sum_{j=1}^ru_j
 + 2u_1+\mathbf1_{\{r<\ell\}}u_{r+1}.
\end{equation} Write the right-hand side as  $\sum_{j=1}^{\ell} b_j u_j$, 
We need to prove that
   $$\sum_{j=1}^{\ell}  b_j u_j \ge \sum_{j=1}^{\ell}  \frac{3}{h} u_j$$
 Indeed,    by  re-writing $u_j$ as a telescoping sum using its successive differences:
   $u_j = \sum_{p=j}^{\ell}(u_p - u_{p+1})$, 
    Then   $$\sum_{j=1}^{\ell} b_j u_j - \frac{3}{h} \sum_{j=1}^{\ell}  u_j = \sum_{p=1}^{\ell}  \left[ \left( \sum_{j=1}^p b_j \right) - \frac{3p}{h} \right] (u_p - u_{p+1}).$$
   Since $u_1 \ge u_2 \ge \dots \ge u_{\ell} \ge 0$, every step difference $(u_p - u_{p+1})$ is non-negative ($u_p - u_{p+1} \ge 0$).   Therefore, to guarantee that the entire sum is non-negative, it suffices to show that every prefix sum of the coefficients dominates $\frac{3p}{h}$:
 $\sum_{j=1}^p b_j \ge \frac{3p}{h}~\text{for all } p = 1, 2, \dots, \ell$.
  Note that, the prefix sums $\sum_{j=1}^p b_j=2 + \frac{p}{h+2}$ for $p\leq r$.   Thus, we need to  check their difference, for $p\le r$:
   $$\left(2 + \frac{p}{h+2}\right) - \frac{3p}{h}.$$
Since this expression is decreasing in $p$ and equals $6/(h(h+2))>0$ at $p=h-1$, we have $\sum_{j=1}^p b_j>3p/h$ for every $1\le p\le r$ with $p\le h-1$.
  For $p > r$: the extra term $\mathbf1_{\{r < \ell\}} u_{r+1}$ adds $1$ to the prefix sum, making it at least $3$, which satisfies $3 \ge \frac{3p}{h}$ since $p \le h$. Hence
\[
 (n+2)(v(G)+av(J_{\mathrm{par}}))\ge\frac3h\sum_ju_j
\]
unless $r=\ell=h$.
\subsection{Full rank-two flags}
It remains to consider $S_1\subsetneq\cdots\subsetneq S_h=T$ with $r(S_j)=2$ and $|S_j|=j+2$. Put $U=\sum_{j=1}^h u_j$.
Lemma \ref{cutoffincidence} gives
\begin{equation}\label{eq:T-intersection}
 |T\cap T_0|\ge h,
 \qquad
 |T\setminus T_0|\le2.
\end{equation}
There are four cases: $T=T_0$; $S_1\not\subseteq T_0$;
$S_1\subseteq T_0$ and $|T\setminus T_0|=1$;
and $S_1\subseteq T_0$ and $|T\setminus T_0|=2$.

\smallskip\noindent\textbf{Case 1: $S_1\not\subset T_0$.} In this case, we use $J_{\mathrm{eq}}$.
Again, notice that, from Lemma \ref{cutoffincidence},  $|S_j\cap T_0|\ge j$ and for any $i\in S_j\cap T_0$, $v(D_i)\ge u_j$, thus 
$ \sum_{i\in T_0}v(D_i)  \ge \sum_{j=1}^{h}u_j =U. $
Consequently
$(n+2)v(G)\ge {U\over  (h+2)}.$
On the other hand, by (\ref{eqterminal}) noting that $a=(n+1)/(n+2)$, 
\[
(n+2) a\,v(J_{\mathrm{eq}})
 \ge
 \frac{3h^2- Q}{h^3}U, 
\]
and thus, noticing  $ Q\le \frac{h^3}{h+2}$ by  (\ref{Qe}), 
\[
(n+2)(v(G)+a v(J_{\mathrm{eq}}))\ge  \left({1\over h+2}  + {3h^2-Q\over h^3}\right)U\ge  \left({1\over h+2} +{3\over h}-{1\over h+2} \right)U= \frac{3U}{h}.
\]
This proves \eqref{key} in Case~1.

In the remaining cases, $S_1\subseteq T_0$. Put
$k=|T\setminus T_0|$, so $0\le k\le2$, and let
$e_1<\cdots<e_k$ be the levels at which the outside indices of $T$
enter the flag. Direct counting gives
\begin{equation}\label{Gstrong}
 (n+2)v(G)\ge
 \frac{U+2u_1-\sum_{\alpha=1}^k u_{e_\alpha}}{h+2}.
\end{equation}
Indeed, the three initial indices contribute at least $3u_1$ since $|S_1|=3$, and each later index contributes its entry-level value. Their lower bound is $U+2u_1$; deleting outside indices subtracts the indicated terms.

\smallskip\noindent\textbf{Case 2: $T=T_0$.}
In this case, we use the parameter b-divisor $J_{\mathrm{par}}$. We have $(n+2)a\,v(J_{\mathrm{par}})\ge2u_1$.  Hence, using $u_1\ge U/h$ and \eqref{Gstrong}, we obtain
\[
 (n+2)(v(G)+av(J_{\mathrm{par}}))\ge\frac{U+2u_1}{h+2}+2u_1\ge\frac{3U}{h}.
\]

\smallskip\noindent\textbf{Case 3: $S_1\subset T_0$ and $|T\setminus T_0|=1$.}
In this case, we use $J_{1h}$. From (\ref{ihI}), 
$$ (n+2) v(a J_{1h})
 \ge  B(pu_1+qu_h),$$ where $p={h-1\over h}$, $q={1\over h}$, and $B=3-(p^2 +pq + q^2/2) ={4h^2+2h-1\over 2h^2}.$ 

By (\ref{Gstrong}), we have $(n+2)v(G)\ge(U+u_1)/(h+2)$, and therefore
\[
\begin{aligned}
&~ (n+2)(v(G)+av(J_{1h}))
 \ge\frac{U+u_1}{h+2}+B(pu_1+qu_h)\\
 &=\left(\frac2{h+2}+Bp\right)u_1
 +\frac1{h+2}\sum_{j=2}^{h-1}u_j
 +\left(\frac1{h+2}+Bq\right)u_h=\sum_{k=1}^h C_k(u_k-u_{k+1}),
\end{aligned}
\]
where $u_{h+1}=0$ and $C_k$ is the sum of the coefficients of $u_1,\ldots,u_k$, namely
\[
 C_k=\frac{k+1}{h+2}+Bp\quad(1\le k\le h-1),
 \qquad C_h=\frac{h+1}{h+2}+B.
\]

For $1\le k\le h-1$,
\[
 C_k-\frac{3k}{h}
 =\frac1{h+2}+Bp+k\left(\frac1{h+2}-\frac3h\right).
\]
Since $1/(h+2)-3/h<0$, this expression decreases with $k$, so its minimum occurs at $k=h-1$. Using $p=(h-1)/h$ and $B=(4h^2+2h-1)/2h^2$, we obtain
\[
\begin{aligned}
 C_{h-1}-\frac{3(h-1)}h
 &=\frac{h}{h+2}
 +\frac{(4h^2+2h-1)(h-1)}{2h^3}
 -\frac{3(h-1)}h\\
 &=\frac{5h^2-5h+2}{2h^3(h+2)}>0.
\end{aligned}
\]
For $k=h$, we have
\[
 C_h-3
 =\frac{h+1}{h+2}+\frac{4h^2+2h-1}{2h^2}-3
 =\frac{3h-2}{2h^2(h+2)}>0.
\]
Thus $C_k\ge3k/h$ for all $1\le k\le h$. Since $u_k-u_{k+1}\ge0$ and $u_{h+1}=0$, we conclude that
\[
 (n+2)(v(G)+av(J_{1h}))
 \ge\sum_{k=1}^h C_k(u_k-u_{k+1})
 \ge\frac3h\sum_{k=1}^h k(u_k-u_{k+1})
 =\frac3h\sum_{k=1}^h u_k
 =\frac{3U}{h}.
\]

\smallskip\noindent\textbf{Case 4: $S_1\subset T_0$ and $|T\setminus T_0|=2$.}  The entry levels satisfy $2\le e_1<e_2\le h$, so $h\ge3$.  Corollary \ref{upperQn} (i) gives
\[
Q\le(h-1)^2-\bigl((h-1)^2-(e_1-1)^2-C_h\bigr)\gamma_2,
\] where $C_h=3h-4+{1\over h-1}$. We consider the following two subcases: 

\smallskip\noindent\textbf{Subcase I: An outside index enters before level \texorpdfstring{$h-1$}{h-1}.}
Suppose $e_1\le h-2$, so $h\ge4$. Corollary~\ref{upperQn}(i) gives
\[
 Q\le(h-1)^2-\bigl((h-1)^2-(h-3)^2-C_h\bigr)\gamma_2.
\]
For $h\ge5$,
\[
 (h-1)^2-(h-3)^2-C_h=h-4-\frac1{h-1}>0,
\]
and hence $Q\le(h-1)^2<h^3/(h+2)$. For $h=4$, the condition $2\le e_1\le h-2$ forces $e_1=2$. Since $C_4=25/3$ and $\gamma_2\le1/2$, we obtain
\[
 Q\le9-\left(9-1-\frac{25}{3}\right)\gamma_2
 =9+\frac{\gamma_2}{3}
 \le\frac{55}{6}<\frac{64}{6}
 =\frac{h^3}{h+2}.
\]
Thus $Q<h^3/(h+2)$ in both cases. Since $u_{e_1},u_{e_2}\le u_1$, \eqref{Gstrong} gives $(n+2)v(G)\ge U/(h+2)$. Combining this with \eqref{eqterminal}, we obtain
\[
 (n+2)(v(G)+av(J_{\mathrm{eq}}))
 \ge\left(\frac1{h+2}+\frac{3h^2-Q}{h^3}\right)U
 \ge\frac{3U}{h}.
\]

\smallskip\noindent\textbf{Subcase II: The outside indices enter at the final two levels}.
We use the basis-dominated b-divisor $J=J_{\mathrm{eq}}\vee J_T$ defined by \eqref{eqterminal}.
Now $(e_1,e_2)=(h-1,h)$. If $U=0$, there is nothing to prove. Normalize $U=1$ and put $t=u_h$. Since $1\le(h-1)u_1+t$,
\[
 u_1-t\ge\frac{1-ht}{h-1}.
\]
Using $u_{h-1}\le u_1$ in \eqref{Gstrong} gives
\begin{equation}\label{At}
 (n+2)v(G)\ge A(t):=\frac1{h+2}+\frac{1-ht}{(h+2)(h-1)}.
\end{equation}
Put $P(Q)=(3h^2-Q)/h^3$. It suffices to show
\begin{equation}\label{affinegoal}
 A(t)+\max\{P(Q),(3-\gamma_2)t\}\ge\frac3h.
\end{equation}
For $0\le X\le1/2$ define
\begin{equation}\label{Qstar}
 Q_h^{\mathrm{sh}}(X)=\frac{h^3((3-X)h-3)}{\Delta_h(X)},\qquad
 \Delta_h(X)=(3-X)h^2+(2-X)h+2X-6.
\end{equation}
The denominator is positive for $h\ge3$. The affine functions $A(t)+P(Q)$ and $A(t)+(3-X)t$ have negative and positive slopes, respectively. Their maximum, minimized over all real $t$, attains its minimum at $t^*=P(Q)/(3-X)$. Substitution gives
\begin{equation}\label{affinediff}
 A(t^*)+P(Q)-\frac3h
 =\frac{\Delta_h(X)}{h^3(3-X)(h+2)(h-1)}\bigl(Q_h^{\mathrm{sh}}(X)-Q\bigr).
\end{equation}
Thus it suffices to prove $Q\le Q_h^{\mathrm{sh}}(\gamma_2)$. 
\begin{lemma}\label{terminalQ}
If $(e_1,e_2)=(h-1,h)$, \begin{equation}\label{eq:Q-sharp-bound}
Q\le Q_h^{\mathrm{sh}}(\gamma_2).
\end{equation}
\end{lemma}

\begin{proof}
First, note that $Q_h^{\mathrm{sh}}(X)$ is decreasing on $[0,1/2]$. Indeed, since \(h\ge3\), we have \(2h^2+3h-6>0\), and hence
\begin{equation}\label{eq:Qsharp-decreasing}
\frac{d}{dX}Q_h^{\mathrm{sh}}(X)
=-\frac{h^3(2h^2+3h-6)}
{\bigl((3-X)h^2+(2-X)h+2X-6\bigr)^2}<0.
\end{equation}
We divide the proof according to the value of \(h\).

\medskip
\noindent\textbf{Case 1: \(h=3,4,5\).}
When $(e_1,e_2)=(h-1,h)$, Corollary~\ref{upperQn}(i) gives
\[
 Q\le(h-1)^2-\bigl((h-1)^2-(h-2)^2-C_h\bigr)\gamma_2,
 \qquad C_h=3h-4+\frac1{h-1}.
\] Since \((h-1)^2-(h-2)^2=2h-3\), we obtain \((h-1)^2-(h-2)^2-C_h=-\bigl(h-1+1/(h-1)\bigr)\). Therefore
\begin{equation}\label{eq:coarse-terminal}
Q\le(h-1)^2+\left(h-1+\frac1{h-1}\right)\gamma_2.
\end{equation}
The function \((h-1)^2+\bigl(h-1+1/(h-1)\bigr)X\) is increasing in \(X\), whereas \(Q_h^{\mathrm{sh}}(X)\) is decreasing by \eqref{eq:Qsharp-decreasing}. Since \(\gamma_2\le1/2\), it is enough to compare these functions at \(X=1/2\). For \(h=3,4,5\), respectively, we have
\[
\begin{aligned}
Q_3^{\mathrm{sh}}\!\left(\frac12\right)
-\left[(3-1)^2+\left(3-1+\frac1{3-1}\right)\frac12\right]
&=\frac3{11}>0,\\
Q_4^{\mathrm{sh}}\!\left(\frac12\right)
-\left[(4-1)^2+\left(4-1+\frac1{4-1}\right)\frac12\right]
&=\frac{32}{123}>0,\\
Q_5^{\mathrm{sh}}\!\left(\frac12\right)
-\left[(5-1)^2+\left(5-1+\frac1{5-1}\right)\frac12\right]
&=\frac{15}{104}>0.
\end{aligned}
\]
Thus \(Q\le Q_h^{\mathrm{sh}}(\gamma_2)\) for \(h=3,4,5\).

\medskip
\noindent\textbf{Case 2: \(h\ge6\), and $\gamma_0>0$.}  By Corollary \ref{upperQn} (ii), it suffices to verify the following three endpoint inequalities:
\[
\begin{aligned}
&Q_h^{\mathrm{sh}}(1/4)-(h-1)^2
-\frac14\left(h-1+\frac1{h-1}\right)\\
&\hspace{12mm}
=\frac{h^4+103h^3-290h^2+234h-44}
{4(h-1)(11h^2+7h-22)}>0,
\end{aligned}
\]
\[
\begin{aligned}
&Q_h^{\mathrm{sh}}(9/25)-(h-1)^2-\frac{7(h-2)}{30}-1\\
&\hspace{12mm}
=\frac{18h^3+3097h^2-8882h+6072}
{30(66h^2+41h-132)}>0,
\end{aligned}
\]
and
\[
Q_h^{\mathrm{sh}}(1/2)-(h-1)^2-\frac{h+3}{5}
=\frac{(h-2)(37h-40)}{5(5h^2+3h-10)}>0.
\]
For the first two inequalities, writing \(h=6+s\) transforms their numerators into
\[
s^4+127s^3+1780s^2+8742s+14464
\]
and
\[
18s^3+3421s^2+30226s+68160,
\]
respectively. Both are positive for \(s\ge0\); all denominators are positive.
Therefore $Q\le Q_h^{\mathrm{sh}}(\gamma_2).$

\medskip
\noindent\textbf{Case 3: \(h\ge6\) and \(\gamma_0=0\).}
Since \(0\le\gamma_2\le\gamma_0\), we have \(\gamma_2=0\). Corollary~\ref{upperQn}(i) gives $Q\le(h-1)^2$. On the other hand, \(Q_h^{\mathrm{sh}}(0)=h^3(3h-3)/(3h^2+2h-6)\), and
\[
Q_h^{\mathrm{sh}}(0)-(h-1)^2
=\frac{(h-1)(h^2+8h-6)}{3h^2+2h-6}>0
\]
for \(h\ge6\). Thus \(Q\le(h-1)^2<Q_h^{\mathrm{sh}}(0)\).

Combining all the cases proves \(Q\le Q_h^{\mathrm{sh}}(\gamma_2)\).
\end{proof}
We took the finite join over all the basis-dominated $\mathbb Q$-Cartier $b$-divisors we used in the every cases we mentioned for all critical flags. It gives a basis-dominated $\mathbb Q$-Cartier $b$-divisor $J$ satisfying $F_{\ff}/c\le G+aJ$ valuationwise. Proposition~\ref{flags} then gives $E/c\le G+aJ$, and Lemma~\ref{interpolationn} proves Theorem~\ref{excessmain} for $h\ge2$.

\bigskip
The choices of the b-divisors we used in the proof above are summarized below. 
\begin{center}
\begin{tabular}{p{.60\textwidth}|p{.31\textwidth}}
\textbf{Case} & \textbf{Basis-dominated b-divisor}\\
\hline
$s\le h+1$ & $J_R$\\
\hline
\multicolumn{2}{l}{\textit{For the remaining rows, assume $s=h+2$.}}\\
Not a full rank-two flag & $J_{\mathrm{par}}$\\
\hline
\multicolumn{2}{l}{\textit{Full rank-two flags, with $T=S_h$:}}\\
$T=T_0$ & $J_{\mathrm{par}}$\\
$S_1\not\subseteq T_0$ & $J_{\mathrm{eq}}$\\
$S_1\subseteq T_0$, $|T\setminus T_0|=1$ & $J_{1h}$\\
$S_1\subseteq T_0$, $|T\setminus T_0|=2$, $e_1\le h-2$ & $J_{\mathrm{eq}}$\\
$S_1\subseteq T_0$, $|T\setminus T_0|=2$, $(e_1,e_2)=(h-1,h)$ & $J_{\mathrm{eq}}\vee J_T$
\end{tabular}
\end{center}

\section{One excess layer, repeated supports, and arbitrary targets}\label{completion}
Assume that each $D_i$ has irreducible support. Let $P_1,\ldots,P_m\in|L|$ be the distinct divisors among $D_1,\ldots,D_q$, and put $B_j=\{i:D_i=P_j\}$. We call $B_j$ the block of indices corresponding to $P_j$. Order these blocks so that
\[
 |B_j|=b_j+1,\qquad b_1\ge b_2\ge\cdots\ge b_m\ge0.
\]
Since all $D_i$ have degree $d$, those with the same irreducible support coincide. Thus every active set is a union of blocks, and every rank-one active set consists of a single block.
\begin{lemma}\label{absent}
Assume $q>N$. Then there are at least $n+1$ distinct supports. Let $S$ be an active set of rank $r$. Choose at most $n-r$ distinct blocks disjoint from $S$, and denote their indices by $\mathcal U$. Then
\begin{equation}\label{absentbound}
 \operatorname{null}(S)+\sum_{j\in\mathcal U}b_j\le h.
\end{equation}
If $n\ge3$ and $T_0$ is a rank-two index set with $|T_0|=h+2$, then $B_j\subseteq T_0$ for every $j$ with $b_j>0$.
\end{lemma}
\begin{proof}
Any collection of at most $n$ hypersurfaces in $\PP^n$ has nonempty intersection. Thus, if there were at most $n$ distinct supports, all $q>N$ divisors would have a common point, contradicting $N$-subgeneral position.

To prove \eqref{absentbound}, put $T=S\cup\bigcup_{j\in\mathcal U}B_j$. Intersecting a maximal-dimensional component of $V_S$ with the $|\mathcal U|$ supports corresponding to these blocks leaves a nonempty intersection of dimension at least $n-r-|\mathcal U|$. Hence $V_T\ne\varnothing$ and $r(T)\le r+|\mathcal U|$, so
\[
 \operatorname{null}(T)\ge |S|+\sum_{j\in\mathcal U}(b_j+1)-r-|\mathcal U|
 =\operatorname{null}(S)+\sum_{j\in\mathcal U}b_j.
\]
Lemma~\ref{nullity} now gives \eqref{absentbound}.

Finally, let $T_0$ have rank two and cardinality $h+2$. If $T_0$ contains some but not all indices of a block, adding a missing index leaves the intersection unchanged and increases the nullity to $h+1$, a contradiction. If a repeated block $B_j$ is entirely absent, then, since $n\ge3$, adding this block leaves a nonempty intersection of codimension at most three. Thus
\[
 \operatorname{null}(T_0\cup B_j)\ge h+2+(b_j+1)-3=h+b_j>h,
\]
again a contradiction. Therefore $T_0$ contains every repeated block in its entirety.
\end{proof}
\subsection{The case \texorpdfstring{$h=1$}{h=1} in dimension at least four}
\begin{proposition}\label{h1}
If $n\ge4$, $h=1$, $q>N$, and either the equations are pairwise coprime or every target has irreducible support, then
\[
 m_f(r,E)\exc\left(\frac{2(n+1)}5+\epsilon\right)T_{f,L}(r).
\]
\end{proposition}
\begin{proof}
First assume pairwise coprimality. If no critical set exists, then $E=0$ and the assertion is immediate. Otherwise, since $h=1$, every critical flag has one member $C$, and Proposition~\ref{flags} gives $E=\bigvee_C F_C$, where $F_C=Y_{\aa_C}$. Recall that $x_C=x_{\aa_C}=\deg Z_{\aa_C}/d^2$, which is zero when $r(C)\ge3$. The b-divisor $J_C=(3-x_C)F_C/(n+1)$ is basis-dominated. Set $J=\bigvee_C J_C$. If $x_C\le1/2$ for every critical set $C$, then $J\ge5E/(2(n+1))$, and Lemma~\ref{interpolationn} proves the assertion.

Otherwise, choose a rank-two critical set $C_0$ for which $x_0:=x_{C_0}>1/2$ is maximal. Since $\operatorname{null}(C_0)=1$, we have $|C_0|=3$. Choose $i_0\in C_0$ and put $D_0=D_{i_0}$. Then $D_0\ge F_{C_0}$. Proposition~\ref{packing} gives $x_C\le1-x_0$ for every other rank-two critical set $C$. The same inequality holds when $r(C)\ge3$, since $x_C=0$ and $x_0\le1$. Set
\[
 a=\frac5{2(2+x_0)},\qquad G=(1-a)D_0.
\]
Then $0<a<1$ and $G\sim_{\mathbb Q}(1-a)L$. For $C_0$, we have
\[
 G+\frac{(n+1)a}{5}J
 \ge\left(1-a+\frac{a(3-x_0)}5\right)F_{C_0}
 =\frac12F_{C_0}.
\]
For every other critical set $C$,
\[
 \frac{(n+1)a}{5}J
 \ge\frac{a(3-x_C)}5F_C
 \ge\frac{a(2+x_0)}5F_C
 =\frac12F_C.
\]
Taking the join over all critical sets gives
\[
 \frac E2\le G+\frac{(n+1)a}{5}J.
\]
Applying Lemma~\ref{interpolationn} with $\lambda_1=2(1-a)$ and $\lambda_2=2(n+1)a/5$ gives
\[
 m_f(r,E)\exc\left(2(1-a)+\frac{2(n+1)a}{5}+\epsilon\right)T_{f,L}(r)
 \le\left(\frac{2(n+1)}5+\epsilon\right)T_{f,L}(r),
\]
since $n\ge4$ and $a\le1$.

If an irreducible support repeats, Lemma~\ref{absent} shows that exactly one block has two indices and all others have one. Let $B$ denote the block which has two indices, and let $P$ be its common divisor. We claim that
\[
 E\le\frac34P+\frac14R.
\]
Indeed, let $S$ be a nonempty active set. Since $S$ is a union of blocks, either $B\subseteq S$ or $B\cap S=\varnothing$. If $B\subseteq S$, then
\[
 \operatorname{null}(S)\le1\le\frac34+\frac{r(S)}4,
\]
because $\operatorname{null}(S)\le h=1$ and $r(S)\ge1$. If $B\cap S=\varnothing$ and $r(S)\le3$, then $n-r(S)\ge1$, so Lemma~\ref{absent}, applied to the block $B$, gives $\operatorname{null}(S)+1\le h=1$. Thus $\operatorname{null}(S)=0$. Finally, if $B\cap S=\varnothing$ and $r(S)\ge4$, then
\[
 \operatorname{null}(S)\le1\le\frac{r(S)}4.
\]
Applying Lemma~\ref{threshold} with $w_i=3/8$ for $i\in B$, $w_i=0$ otherwise, and $b=1/4$ gives $E\le3P/4+R/4$, proving the claim.

Consequently,
\[
 E\le\frac34P+\frac14R=\frac34P+\frac{n+1}{4}J_R.
\]
Since $P\sim L$ and $J_R$ is basis-dominated, Lemma~\ref{interpolationn} with $\lambda_1=3/4$ and $\lambda_2=(n+1)/4$ gives
\[
 m_f(r,E)\exc\left(\frac{n+4}{4}+\epsilon\right)T_{f,L}(r)
 \le\left(\frac{2(n+1)}5+\epsilon\right)T_{f,L}(r),
\]
where the last inequality follows from $n\ge4$.
\end{proof}
For $h=0$, Lemma~\ref{nullity} gives $E=0$. Together with Section~\ref{coprime} and Proposition~\ref{h1}, this proves Theorem~\ref{excessmain} in every case.
\subsection{Repeated supports for \texorpdfstring{$n\ge4$ and $h\ge2$}{n at least 4 and h at least 2}}
Assume $q>n+1+(n+2)h/3$ and that at least one block is repeated. Lemma~\ref{absent} gives $0<b_1+b_2\le h$. Throughout this subsection, we use the basis-dominated b-divisor $J_R=R/(n+1)$. Suppose that an effective $\mathbb Q$-divisor $G$ satisfies
\begin{equation}\label{repeatinter}
 \frac E{2h}\le G+\frac a5R,\qquad
 G\sim_{\mathbb Q}(1-a)L,\qquad 0\le a\le\frac56.
\end{equation}
Since $aR/5=(n+1)aJ_R/5$, Lemma~\ref{interpolationn} gives, for every $\epsilon>0$,
\begin{equation}\label{repeatcost}
 m_f(r,E)\exc\bigl(2h(1-a+\tfrac{(n+1)a}{5})+\epsilon\bigr)T_{f,L}(r)
 \le\bigl(\tfrac{(n+2)h}{3}+\epsilon\bigr)T_{f,L}(r).
\end{equation}
The last inequality follows from $n\ge4$ and $a\le5/6$.

\smallskip\noindent\textbf{Case 1: $b_1+b_2\ge h/3$.}
Put $G=w_1P_1+w_2P_2$, where $w_1,w_2\ge0$ and $a\in[0,5/6]$ are rational numbers to be specified below, with $w_1+w_2+a=1$. For a nonempty active set $S$, put $\delta_j=\mathbf1_{\{B_j\subseteq S\}}$ for $j=1,2$, and set $u=b_1\delta_1+b_2\delta_2$. It suffices to prove
\begin{equation}\label{repeatthreshold}
 w_1\delta_1+w_2\delta_2+\frac a5r(S)\ge\frac{\operatorname{null}(S)}{2h}.
\end{equation}
If $r(S)=2$, Lemma~\ref{absent}, applied to the blocks among $B_1,B_2$ disjoint from $S$, gives $\operatorname{null}(S)\le h-b_1-b_2+u$. If $r(S)=3$ and at least one of these blocks is absent, the largest repetition number among the absent blocks is at least $(b_1+b_2-u)/2$. Applying Lemma~\ref{absent} to that block gives $\operatorname{null}(S)\le h-(b_1+b_2-u)/2$. If both blocks are present, the same bound follows from $\operatorname{null}(S)\le h$.

For $h/3\le b_1+b_2\le2h/3$, take
\[
 w_j=\frac{b_j}{6(b_1+b_2)}\quad(j=1,2),\qquad a=\frac56.
\]
Then $w_1+w_2+a=1$. If $r(S)=1$, then $S=B_j$ for some $j$. For $j=1,2$, the left-hand side minus the right-hand side of \eqref{repeatthreshold}, multiplied by $2h$, is
\[
 \frac h3+b_j\bigl(\tfrac h{3(b_1+b_2)}-1\bigr)
 \ge0.
\]
For $j\ge3$, we have $\operatorname{null}(S)=b_j\le b_2\le(b_1+b_2)/2\le h/3$, so $\operatorname{null}(S)/2h\le1/6=a/5$.

If $r(S)=2$, the same difference is at least
\[
 \frac{hu}{3(b_1+b_2)}+\frac{2h}{3}-(h-b_1-b_2+u)
 =(b_1+b_2-u)\bigl(1-\tfrac h{3(b_1+b_2)}\bigr)\ge0.
\]
If $r(S)\ge3$, then
\[
 \frac a5r(S)=\frac{r(S)}6\ge\frac12\ge\frac{\operatorname{null}(S)}{2h}.
\]
Thus \eqref{repeatthreshold} holds in this range.

For $2h/3\le b_1+b_2\le h$, put
\[
 \Lambda=\frac{5(b_1+b_2)-2h}{8h},\qquad
 w_j=\frac{\Lambda b_j}{b_1+b_2}\quad(j=1,2),\qquad
 a=\frac{5(2h-b_1-b_2)}{8h}.
\]
Then $w_1+w_2+a=1$ and $0\le a\le5/6$. The left-hand side minus the right-hand side of \eqref{repeatthreshold}, multiplied by $2h$, is
\[
 \Delta=\frac{5(b_1+b_2)-2h}{4(b_1+b_2)}u+\frac{2h-b_1-b_2}{4}r(S)-\operatorname{null}(S).
\]
If $S=B_j$ with $j=1,2$, then
\[
 \Delta=\frac{2h-b_1-b_2}{4}\bigl(1-\tfrac{b_j}{b_1+b_2}\bigr)\ge0.
\]
If $S=B_j$ with $j\ge3$, Lemma~\ref{absent} gives $b_j\le b_3\le h-b_1-b_2$, and hence
\[
 \Delta\ge\frac{2h-b_1-b_2}{4}-(h-b_1-b_2)
 =\frac{3(b_1+b_2)-2h}{4}\ge0.
\]
If $r(S)=2$, using $\operatorname{null}(S)\le h-b_1-b_2+u$ and $u\le b_1+b_2$, we obtain
\[
 \Delta\ge\frac{b_1+b_2}{2}-\frac{2h-b_1-b_2}{4(b_1+b_2)}u
 \ge\frac{3(b_1+b_2)-2h}{4}\ge0.
\]
If $r(S)=3$, using $\operatorname{null}(S)\le h-(b_1+b_2-u)/2$, we obtain
\[
 \Delta\ge\frac{2h-b_1-b_2}{4}+\frac{3(b_1+b_2)-2h}{4(b_1+b_2)}u\ge0.
\]
Finally, if $r(S)\ge4$, then
\[
 \frac a5r(S)\ge\frac{2h-b_1-b_2}{2h}\ge\frac12\ge\frac{\operatorname{null}(S)}{2h}.
\]
Thus \eqref{repeatthreshold} holds in both ranges. Applying Lemma~\ref{threshold} gives \eqref{repeatinter}.

\smallskip\noindent\textbf{Case 2: $1\le b_1+b_2<h/3$ and the largest rank-two set has size $s\le h+1$.}
Choose a rank-two set $T_0$ with $|T_0|=s$, and put
\[
 G=\frac h{3s(2h+5)}\sum_{i\in T_0}D_i,\qquad
 a=\frac{5(h+3)}{3(2h+5)}.
\]
Then $G\sim_{\mathbb Q}(1-a)L$. We estimate $D$ directly by proving
\begin{equation}\label{Ddirect}
 \frac D{2h+5}\le G+\frac a5R.
\end{equation}
By Lemma~\ref{threshold}, it suffices to verify
\[
 \frac hs|S\cap T_0|+(h+3)r(S)\ge3|S|
\]
for every nonempty active set $S$.

If $r(S)=1$, then $|S|\le b_1+1<(h+3)/3$, so the rank term alone suffices. If $r(S)\ge3$, then
\[
 (h+3)r(S)-3|S|\ge h(r(S)-3)\ge0.
\]
If $r(S)=2$, then $|S|\le s$. Lemma~\ref{cutoffincidence} gives $|S\cap T_0|\ge(s+|S|-h-4)_+$. It therefore suffices to show that
\[
 F_s(t):=\frac hs(s+t-h-4)_++2h+6-3t\ge0
 \qquad(0\le t\le s).
\]
If $s<(h+4)/2$, then
\[
 F_s(t)\ge2h+6-3s>\frac h2>0.
\]
Otherwise, the slopes of $F_s$ are $-3$ and $h/s-3$, both negative, so its minimum occurs at $t=s$. We have
\[
 sF_s(s)=-3s^2+(4h+6)s-h^2-4h.
\]
This polynomial is concave in $s$ and has values $h(h+4)/4$ and $3$ at the endpoints of $[(h+4)/2,h+1]$, respectively. Hence $F_s(s)>0$, proving \eqref{Ddirect}.

Since $J_R=R/(n+1)$ is basis-dominated, Lemma~\ref{interpolationn} applied to \eqref{Ddirect} gives the coefficient
\[
 (2h+5)\left(1-a+\frac{(n+1)a}{5}\right)
 =n+1+\frac{(n+2)h}{3}.
\]

\smallskip\noindent\textbf{Case 3: $1\le b_1+b_2<h/3$ and a rank-two set $T_0$ has size $h+2$.}
By Lemma~\ref{absent}, $T_0$ contains every repeated block. Put
\[
 \theta=\min\{b_1/h,1/4\},\qquad
 \alpha=\frac{1+2\theta}{6(h+2)},\qquad a=\frac{5(1-\theta)}6,\qquad
 G=\frac{\theta}{2}P_1+\alpha\sum_{i\in T_0}D_i.
\]
We have $h\ge4$, $1/h\le\theta\le b_1/h$, $\theta\le1/4$, and $\theta/2+(h+2)\alpha+a=1$. To prove \eqref{repeatinter}, it suffices to verify
\[
 \frac{\theta}{2}\delta_1+\alpha|S\cap T_0|+\frac a5r(S)\ge\frac{\operatorname{null}(S)}{2h}.
\]
If $S=B_1$, then
\[
 \frac{\theta}{2}+\frac a5=\frac{1+2\theta}{6}\ge\frac16>\frac{b_1}{2h}.
\]
If $S=B_j$ with $j\ge2$, then $\operatorname{null}(S)=b_j\le b_2\le(b_1+b_2)/2<h/6$, so
\[
 \frac{\operatorname{null}(S)}{2h}<\frac1{12}<\frac a5.
\]
If $r(S)=3$ and $B_1\subseteq S$, then $\theta/2+3a/5=1/2\ge\operatorname{null}(S)/2h$. If $r(S)=3$ and $B_1\cap S=\varnothing$, Lemma~\ref{absent}, applied to the absent block $B_1$, gives $\operatorname{null}(S)\le h-b_1$. Since $\theta\le b_1/h$, we obtain
\[
 \frac{3a}{5}=\frac{1-\theta}{2}\ge\frac{h-b_1}{2h}\ge\frac{\operatorname{null}(S)}{2h}.
\]
For $r(S)\ge4$, we have
\[
 \frac a5r(S)\ge\frac{2(1-\theta)}3\ge\frac12\ge\frac{\operatorname{null}(S)}{2h}.
\]

It remains to consider $r(S)=2$. Lemma~\ref{cutoffincidence} gives $|S\cap T_0|\ge|S|-2=\operatorname{null}(S)$. Define
\[
 H_{\delta_1}(t)=\frac{\theta}{2}\delta_1+\bigl(\alpha-\tfrac1{2h}\bigr)t+\frac{1-\theta}{3},
 \qquad \delta_1\in\{0,1\},
\]
the left-hand side minus the right-hand side of the required inequality is at least $H_{\delta_1}(\operatorname{null}(S))$. Both functions are decreasing. If $\delta_1=1$, then
\[
 H_1(\operatorname{null}(S))\ge H_1(h)
 =\frac{\theta(3h+2)-2}{6(h+2)}>0,
\]
since $\theta\ge1/h$. If $\delta_1=0$, Lemma~\ref{absent} gives $\operatorname{null}(S)\le h-b_1$, and hence
\[
 H_0(\operatorname{null}(S))\ge H_0(h-b_1)
 =\frac{b_1(h+3)-h-h\theta(b_1+2)}{3h(h+2)}
 \ge\frac{(b_1-1)(h-b_1)}{3h(h+2)}\ge0,
\]
where we used $\theta\le b_1/h$. Applying Lemma~\ref{threshold} proves \eqref{repeatinter}.

Cases 1 and 3 give \eqref{repeatcost}; adding the rank proximity estimate yields the required total coefficient. Case 2 estimates $D$ directly.

\subsection{Dimensions at most three}
Assume $h>0$, $q>n+1+2h$, and that each $D_i$ has irreducible support. For $n=1$, every nonempty active set has rank one, so $E\le hR$. The rank estimate therefore gives, for every $\epsilon>0$,
\[
 m_f(r,E)\exc(2h+\epsilon)T_{f,L}(r).
\]

For $n=2$, suppose every block has one index. If $r(S)=1$, then $S$ consists of one index and $\operatorname{null}(S)=0$. If $r(S)=2$, then $\operatorname{null}(S)\le h=(h/2)r(S)$. Thus Lemma~\ref{threshold} gives $E\le(h/2)R$. Applying the rank estimate, we obtain
\[
 m_f(r,E)\exc\bigl(\tfrac{3h}{2}+\epsilon\bigr)T_{f,L}(r)
 \le(2h+\epsilon)T_{f,L}(r).
\]
Otherwise, $b_1+b_2>0$, and we put
\[
 G=\frac{b_1P_1+b_2P_2}{4(b_1+b_2)},\qquad a=\frac34.
\]
We claim that $E/2h\le G+R/4=G+aJ_R$. If $r(S)=2$, then $r(S)/4=1/2\ge\operatorname{null}(S)/2h$. If $S=B_j$ with $j=1,2$, then
\[
 \frac{b_j}{4(b_1+b_2)}+\frac14-\frac{b_j}{2h}
 \ge\frac{b_1+b_2-b_j}{4(b_1+b_2)}\ge0,
\]
since $b_1+b_2\le h$. If $S=B_j$ with $j\ge3$, then $\operatorname{null}(S)=b_j\le b_2$. By Lemma~\ref{absent}, $b_1+b_2\le h$, so $\operatorname{null}(S)/2h\le1/4$. Lemma~\ref{threshold} proves the claim, and Lemma~\ref{interpolationn} gives
\[
 m_f(r,E)\exc(2h+\epsilon)T_{f,L}(r).
\]

For $n=3$, suppose $b_1<h/3$. If $r(S)=1$, then $S=B_j$ for some $j$, so $\operatorname{null}(S)=b_j\le b_1<h/3<h/2$. If $r(S)\ge2$, then $\operatorname{null}(S)\le h\le(h/2)r(S)$. Thus Lemma~\ref{threshold} gives $E\le(h/2)R$. Applying the rank estimate, we obtain
\[
 m_f(r,E)\exc(2h+\epsilon)T_{f,L}(r).
\]
Otherwise, $b_1\ge h/3$, and we put
\[
 G=\frac{b_1P_1+b_2P_2}{3(b_1+b_2)},\qquad a=\frac23.
\]
We claim that $E/2h\le G+R/6=G+aJ_R$. Lemma~\ref{absent} gives $b_1+b_2+b_3\le h$. Since $b_1\ge b_2\ge b_3$, we have $b_j\le b_3\le h/3$ for every $j\ge3$. If $S=B_j$ with $j=1,2$, then
\[
 \frac{b_j}{3(b_1+b_2)}+\frac16-\frac{b_j}{2h}
 \ge\frac{b_j}{3(b_1+b_2)}+\frac16-\frac{b_j}{2(b_1+b_2)}
 =\frac{b_1+b_2-b_j}{6(b_1+b_2)}\ge0.
\]
If $S=B_j$ with $j\ge3$, then $\operatorname{null}(S)/2h\le1/6$. If $r(S)=3$, then $r(S)/6=1/2\ge\operatorname{null}(S)/2h$.

Suppose $r(S)=2$. If neither $B_1$ nor $B_2$ is present, Lemma~\ref{absent} gives $\operatorname{null}(S)\le h-b_1\le2h/3$, so $\operatorname{null}(S)/2h\le1/3=r(S)/6$. If both $B_1$ and $B_2$ are contained in $S$, then
\[
 \frac{b_1+b_2}{3(b_1+b_2)}+\frac{r(S)}6
 =\frac23\ge\frac{\operatorname{null}(S)}{2h},
\]
since $r(S)=2$ and $\operatorname{null}(S)\le h$. If only $B_i$ is present and $B_j$ is absent, where $\{i,j\}=\{1,2\}$, then $\operatorname{null}(S)\le h-b_j$, and
\[
 \frac{b_i}{3(b_1+b_2)}+\frac13-\frac{h-b_j}{2h}
 =\frac{b_i}{3(b_1+b_2)}-\frac16+\frac{b_j}{2h}
 \ge\frac{b_i}{6(b_1+b_2)}\ge0,
\]
since $b_1+b_2\ge h/3$. Lemma~\ref{threshold} proves the claim, and Lemma~\ref{interpolationn} gives
\[
 m_f(r,E)\exc(2h+\epsilon)T_{f,L}(r).
\]
This, together with the rank proximity estimate gives
\[
 m_f(r,D)\exc(n+1+2h+\epsilon)T_{f,L}(r)
\]
for $1\le n\le3$.

\subsection{Completion of the proof}
We now return to arbitrary effective hypersurfaces $D_1,\dots,D_q$. Write
\[
 D_i=\sum_{j=1}^{s_i}m_{ij}P_{ij},\qquad
 p_{ij}=\frac{m_{ij}\deg P_{ij}}{\deg D_i},
\]
where, for each $i$, the $P_{ij}$ are distinct reduced irreducible hypersurfaces. Then $p_{ij}>0$ and $\sum_{j=1}^{s_i}p_{ij}=1$. For each tuple $\mathbf j=(j_1,\dots,j_q)$ with $1\le j_i\le s_i$, put $ p_{\mathbf j}=\prod_{i=1}^q p_{ij_i},$ then $\sum_{\mathbf j}p_{\mathbf j}=1$. Choose a common multiple $d$ of the degrees of all $P_{ij}$, and define $D_i^{\mathbf j}=\frac d{\deg P_{ij_i}}P_{ij_i}\in|\OO_{\PP^n}(d)|.$ For every $\mathbf j$, $D_1^{\mathbf j},\dots,D_q^{\mathbf j}$ remain in $N$-subgeneral position, since $\supp D_i^{\mathbf j}\subseteq\supp D_i$. If the selected supports are distinct, their defining equations are pairwise coprime; otherwise, the preceding arguments apply. It therefore gives, after division by $d$,
\[
 \sum_i\frac{m_f(r,P_{ij_i})}{\deg P_{ij_i}}
 \exc(K_{n,h}+\epsilon)T_f(r)
\]
for every $\mathbf j$ and every $\epsilon>0$.

Taking the weighted sum with weights $p_{\mathbf j}$ and using $\sum_{\mathbf j:j_i=j}p_{\mathbf j}=p_{ij}$, we have
\begin{align*}
 \sum_{\mathbf j}p_{\mathbf j}\sum_i
 \frac{m_f(r,P_{ij_i})}{\deg P_{ij_i}}
 &=\sum_i\sum_{j=1}^{s_i}\frac{m_{ij}}{\deg D_i}m_f(r,P_{ij})=\sum_i\frac{m_f(r,D_i)}{\deg D_i}+O(1).
\end{align*}
Thus
\[
 \sum_i\frac{m_f(r,D_i)}{\deg D_i}
 \exc(K_{n,h}+\epsilon)T_f(r)+O(1).
\]
This proves Theorem~\ref{main}.

\section*{AI disclosure}
During the preparation of this manuscript, OpenAI's ChatGPT was used to improve the clarity and exposition of the text and to assist in exploring and refining certain mathematical arguments. All mathematical results and proofs were independently examined and verified by the authors, who take full responsibility for the content and correctness of the manuscript.


\begin{thebibliography}{99}

\bibitem{Cartan}
H.~Cartan, Sur les z\'eros des combinaisons lin\'eaires de $p$ fonctions holomorphes donn\'ees, \emph{Mathematica (Cluj)} \textbf{7} (1933), 80--103.

\bibitem{Fulton}
W.~Fulton, \emph{Intersection Theory}, second edition, Springer-Verlag, Berlin, 1998.

\bibitem{HeierLevin}
G.~Heier and A.~Levin, A Schmidt--Nochka theorem for closed subschemes in subgeneral position, \emph{J. reine angew. Math.} \textbf{819} (2025), 205--229.
\href{https://doi.org/10.1515/crelle-2024-0085}{doi:10.1515/crelle-2024-0085}.
Author manuscript: \url{https://arxiv.org/abs/2308.11460}.

\bibitem{HunekeSwanson}
C.~Huneke and I.~Swanson, \emph{Integral Closure of Ideals, Rings, and Modules}, London Mathematical Society Lecture Note Series, vol.~336, Cambridge University Press, Cambridge, 2006.

\bibitem{Kollar2013}
J.~Koll\'ar, \emph{Singularities of the Minimal Model Program}, with the collaboration of S.~Kov\'acs, Cambridge Tracts in Mathematics, vol.~200, Cambridge University Press, Cambridge, 2013.

\bibitem{Lazarsfeld}
R.~Lazarsfeld, \emph{Positivity in Algebraic Geometry I--II}, Springer-Verlag, Berlin, 2004.

\bibitem{Lipman}
J.~Lipman, Rational singularities, with applications to algebraic surfaces and unique factorization, \emph{Publ. Math. Inst. Hautes \'Etudes Sci.} \textbf{36} (1969), 195--279.

\bibitem{Matsumura}
H.~Matsumura, \emph{Commutative Ring Theory}, Cambridge University Press, Cambridge, 1986.

\bibitem{Nochka}
E.~I.~Nochka, On the theory of meromorphic functions, \emph{Dokl. Akad. Nauk SSSR} \textbf{269} (1983), 547--552.

\bibitem{NorthcottRees}
D.~G.~Northcott and D.~Rees, Reductions of ideals in local rings, \emph{Proc. Cambridge Philos. Soc.} \textbf{50} (1954), 145--158.

\bibitem{ReesSally}
D.~Rees and J.~D.~Sally, General elements and joint reductions, \emph{Michigan Math. J.} \textbf{35} (1988), 241--254.

\bibitem{ReesSharp}
D.~Rees and R.~Y.~Sharp, On a theorem of B.~Teissier on multiplicities of ideals in local rings, \emph{J. London Math. Soc.} (2) \textbf{18} (1978), 449--463.

\bibitem{Ru97}
M.~Ru, On the general form of the second main theorem, \emph{Trans. Amer. Math. Soc.} \textbf{349} (1997), 5093--5105.

\bibitem{Ru2004}
M.~Ru, A defect relation for holomorphic curves intersecting hypersurfaces, \emph{Amer. J. Math.} \textbf{126} (2004), 215--226.

\bibitem{Ru2009}
M.~Ru, Holomorphic curves into algebraic varieties, \emph{Ann. of Math.} (2) \textbf{169} (2009), 255--267.

\bibitem{Ru2016}
M.~Ru, A defect relation for holomorphic curves intersecting general divisors on projective varieties, \emph{J. Geom. Anal.} \textbf{26} (2016), no.~4, 2751--2776.

\bibitem{RuBook}
M.~Ru, \emph{Nevanlinna Theory and Its Relation to Diophantine Approximation}, second edition, World Scientific, Singapore, 2021.

\bibitem{RuVojta}
M.~Ru and P.~Vojta, A birational Nevanlinna constant and its consequences, \emph{Amer. J. Math.} \textbf{142} (2020), 957--991.

\bibitem{RuWong}
M.~Ru and P.-M.~Wong, Integral points of $P^n-\{2n+1\text{ hyperplanes in general position}\}$, \emph{Invent. Math.} \textbf{106} (1991), 195--216.

\bibitem{Sturmfels}
B.~Sturmfels, \emph{Algorithms in Invariant Theory}, second edition, Texts and Monographs in Symbolic Computation, Springer, Vienna, 2008.

\bibitem{VojtaNochka}
P.~Vojta, On the Nochka--Chen--Ru--Wong proof of Cartan's conjecture, \emph{J. Number Theory} \textbf{125} (2007), 229--234.
\url{https://arxiv.org/abs/math/0511459}.

\bibitem{Vojta2023}
P.~Vojta, Birational Nevanlinna constants, beta constants, and Diophantine approximation to closed subschemes, \emph{J. Th\'eor. Nombres Bordeaux} \textbf{35} (2023), 17--61.

\end{thebibliography}
\end{document}